\documentclass[11pt,reqno]{amsart}

\usepackage[top=1in, bottom=1in, left=1.3in, right=1.3in]{geometry}
\usepackage{changes}

\usepackage{amsmath}
\usepackage{amssymb}
\usepackage{amsthm}
\usepackage{verbatim}
\usepackage{graphicx}
\usepackage{graphics}
\usepackage{color}
\usepackage{enumerate}
\usepackage{mathrsfs}
\usepackage{booktabs}
\usepackage[toc,page]{appendix}
\usepackage{enumerate}
\usepackage{mathrsfs}
\usepackage{fancyhdr}
\usepackage{amsopn, amstext, amscd,pifont}
\usepackage{amssymb,bm, cite}
\usepackage[all]{xy}
\usepackage{color}
\usepackage{graphicx,hyperref,float}
\usepackage{float}
\usepackage{listings}
\usepackage{setspace}
\usepackage{url}
\usepackage{paralist}
\usepackage{subcaption}
\usepackage{stmaryrd}
\usepackage{tikz-cd}

\usepackage{graphicx,pgf}
\usepackage{float}
\usepackage{enumitem}

\usepackage{fancyhdr}

\numberwithin{equation}{section}

\theoremstyle{plain}

\newtheorem{theorem}{Theorem}[section]
\newtheorem{proposition}[theorem]{Proposition}
\newtheorem{lemma}[theorem]{Lemma}
\newtheorem{corollary}[theorem]{Corollary}

\theoremstyle{definition}
\newtheorem{definition}[theorem]{Definition}

\newtheorem{remark}[theorem]{Remark}

\graphicspath{{images/}}

\renewcommand{\a}{\alpha}

\renewcommand{\d}{\delta}

\newcommand{\n}{\nu}

\newcommand{\PP}{{\mathbb{P}}}

  {\end{list}}

\title[Realization and Applications]{Type II Cycles of Non-Archimedean Polynomials: Realization and Applications}
\author{Liang-Chung Hsia}
\address{Department of Mathematics, National Taiwan Normal University, Taipei, Taiwan, ROC}
\email{hsia@math.ntnu.edu.tw}

\author{Hongming Nie}
\address{Los Angeles, CA 90089, USA}
\email{hongming.i.nie@gmail.com}

\author{Chenxi Wu}
\address{Department of Mathematics, University of Wisconsin?Madison, 480 Lincoln Drive, Madison, WI 53706, USA}
\email{cwu367@math.wisc.edu}

\begin{document}

\begin{abstract}
We establish a realization result for period-degree data in non-archimedean polynomial dynamics. Let $\mathbb{C}_v$ be a complete algebraically closed non-archimedean field of characteristic $0$ and residue characteristic $p\ge 0$. For $p=0$ or every $2\le d\le p$, we completely characterize the finite collections of period and local-degree
data that occur on the repelling type II cycles of degree $d$ polynomials over $\mathbb C_v$. The proof proceeds by constructing  polynomial-like harmonic morphisms of metric trees with the prescribed data and then lifting such morphisms to polynomials over $\mathbb{C}_v$. We then derive two applications. First, we completely characterize the Artin-Mazur zeta functions associated with the classical repelling periodic points of such polynomials. Second, we give the collections of period-degree pairs arising from rescaling limits of degenerating holomorphic families of complex polynomials.
\end{abstract}
\maketitle

\tableofcontents

\section{Introduction}\label{sec:intro}
Much of polynomial dynamics can be encoded by the dynamics on metrized trees. For a complex polynomial with disconnected Julia set, DeMarco and McMullen \cite{DeMarco08} associated a polynomial tree to its basin of infinity and use the induced tree dynamics to study degenerations and compactifications of polynomial moduli spaces.  In the non-archimedean setting, the Berkovich affine line itself has a natural tree structure. Trucco \cite{Trucco14} exploited this structure to describe the Julia sets of tame polynomials and to relate their geometry to the behavior of critical orbits. Building on this framework, Kiwi and the second author  \cite{Kiwi22} classified the basins of infinity of tame polynomials up to analytic conjugacy and characterized the closure of the tame shift locus in terms of the Fatou set.

These constructions begin with a polynomial and extract an associated dynamical tree. A natural inverse problem asks which abstract tree dynamical systems arise from polynomials. An important precedent is the realization theorem of DeMarco and McMullen, which asserts that every metrized polynomial-like tree is the quotient tree from a complex polynomial \cite[Theorem 1.2]{DeMarco08}. Their theorem takes as input a complete metrized tree map, including its global branching structure and local degrees.
A second relevant framework is the lifting theory of Amini, Baker, Brugallé, and Rabinoff \cite{Amini15,Amini15II}. They establish general theorems for lifting tame harmonic morphisms of metrized complexes to morphisms of algebraic curves. The input to these theorems consists not only of a harmonic morphism of the underlying finite metric graphs but also of compatible morphisms between the residue curves at the vertices, with ramification profiles prescribed by the directional degrees.

Our realization problem starts with considerably less information. We prescribe only finitely many integers: the periods of repelling type II cycles and the nontrivial local degrees occurring along those cycles. 
 We determine precisely when this finite numerical datum can be completed to a polynomial-like tree map and then lifted to a non-archimedean polynomial.

\subsection{Initial data and  realization theorem}
 Throughout the paper, let $\mathbb C_v$ be a complete algebraically closed non-archimedean field of characteristic $0$, and let $p\geq 0$ be its residue characteristic.

We first introduce the numerical data to be realized. 
\begin{definition}\label{def:admissible}
For an integer $d\ge 2$, an \emph{initial datum} of degree $d$ is a triple  
$$\mathcal{D}:=\left((d_i)_{i=1}^n, (E_j)_{j=1}^m, (a_i)_{j=1}^m\right),$$  
with $1\le m\le n$,
consisting of the following:
\begin{itemize}
\item a finite sequence of integers $d_1,\cdots,d_n$ with $2\le d_i\le d-1$ for each $1\le i\le n$; 
\item a partition $E_1,\cdots,E_m$, each as a mulltiset, of the sequence $(d_1,\cdots,d_n)$; 
\item a sequence of integers $a_1,\cdots,a_m$ with $a_j\ge |E_j|$ for $1\le j\le m$.
\end{itemize}
We say that $\mathcal{D}$ is \emph{admissible} if 
\begin{equation}\label{equ:a}
d\ge \sum_{i=1}^n(d_i-1)+2;
\end{equation} 
and 
\begin{equation}\label{equ:b}
\sum_{j: a_j=1}\prod_{b\in E_j} b\le d.
\end{equation} 
\end{definition}
In Definition \ref{def:admissible}, the pair $(a_j,E_j)$ is intended to describe a repelling type~II orbit of exact period $a_j$, together with the multiset of nontrivial local degrees occurring along that orbit. The condition $a_j\geq |E_j|$ allows the remaining points of the orbit to have local degree one. Inequality \eqref{equ:a} is the global critical-degree constraint. Inequality \eqref{equ:b} is a separate fixed-point constraint.

 Every  polynomial $f\in\mathbb{C}_v[z]$ of degree $d\ge 2$ extends naturally to the Berkovich projective line  $\mathbb{P}^{1,an}$ over $\mathbb{C}_v$. We say a polynomial $f\in \mathbb{C}_v[z]$ realizes an initial datum $\left((d_i)_{i=1}^n, (E_i)_{i=1}^m, (a_i)_{i=1}^m\right)$ of degree $d$ if $f$ has degree $d$ and has exactly $m$ type II repelling cycles $\mathcal{O}_1,\cdots, \mathcal{O}_m$  so that, for every $1\leq i\leq m$,
 \begin{enumerate}
 \item $\mathcal{O}_i$ has exact period  $a_i$, and 
 \item the multiset of non-trivial degrees at the points in $\mathcal{O}_i$  coincides with  $E_i$, that is $\{\deg_xf: x\in\mathcal{O}_i, \deg_x\ge 2\}=E_i$.
 \end{enumerate}

Our main theorem gives a characterization of the realizable data.
\begin{theorem}\label{thm:intro-realization}
Let $d\geq 2$ be an integer, and assume that either $p=0$ or $p>d$. An initial datum $\mathcal D$ of degree $d$ is realized by a polynomial in $\mathbb{C}_v[z]$ if and only if $\mathcal D$ is admissible.
\end{theorem}

The necessity of the admissibility conditions follows from Trucco's description of the Julia sets of tame polynomials in \cite{Trucco14}, together with the local- and global-degree identities for polynomial maps. Our principal contribution is the converse: every admissible initial datum is realized by a polynomial.

The proof has two main parts. The first part is combinatorial. Starting from an admissible datum, we construct an infinite rooted metric tree $T$ with a distinguished end, a tree map
$F:T\to T$, and a compatible degree function realizing the prescribed periods and local degrees. The main difficulty is to arrange the periodic rays while simultaneously satisfying the subharmonicity inequalities and the global degree constraint. The construction is inductive: periodic ray cycles are inserted one at a time, while the local degrees are propagated along the paths toward infinity in such a way that the required degree identities remain valid.

The second part is algebraic. We complete the constructed tree map to a harmonic morphism and equip it with the residue data required to obtain a harmonic morphism of metrized complexes. At every vertex, the local morphism between the residue curves is chosen compatibly with the induced map on tangent spaces and with the prescribed directional degrees. The tame lifting theorem for harmonic morphisms of metrized complexes then produces a morphism of algebraic curves over $\mathbb C_v$. The source and target curves have genus zero, and the distinguished end is the unique end lying above infinity. After identifying the source and target with $\mathbb P^1$ and choosing suitable coordinates, the lifted morphism is therefore represented by a polynomial.

\begin{remark}\label{rem:no-critical}
In the setting of Theorem \ref{thm:intro-realization},  for an admissible  initial datum $\mathcal D$, our construction in \S\ref{sec:tree-poly} yields a realizing polynomial with no classical critical points in its Julia set, see Theorem \ref{thm:poly-like thm}
\end{remark}

\subsection{Applications}
The realization theorem has two applications developed in this paper. Both are governed by the same invariant. If $\mathcal O_j$ is a repelling type~II cycle with nontrivial local-degree multiset $E_j$, then $\prod_{b\in E_j}b$ is the local degree of the first-return map at every point of $\mathcal O_j$. In the first application, the pairs $(a_j,\prod_{b\in E_j}b)$ determine the Artin--Mazur zeta function. In the second, they become the period--degree pairs of rescaling limits.

\subsection*{Artin--Mazur zeta function of polynomials}
Our first application of Theorem~\ref{thm:intro-realization} is a characterization of the Artin--Mazur zeta function obtained by counting classical repelling periodic points of polynomials.

Let $K$ be a valued field, and let $\phi\in K(z)$ be a rational map. For every $n\geq 1$, denote by
$\operatorname{Fix}_{\mathrm{rep}}\bigl(K,\phi^{\circ n}\bigr)$ the set of repelling fixed points of \(\phi^{\circ n}\) in \(\mathbb P^1(K)\). We define
$$\zeta_\phi(K,t):=\exp\left(\sum_{n=1}^{\infty}\left|\operatorname{Fix}_{\mathrm{rep}}\bigl(K,\phi^{\circ n}\bigr)\right|\frac{t^n}{n}\right).$$
This is the Artin-Mazur zeta function of the dynamical system obtained by restricting $\phi$ to its classical repelling periodic points.

The rationality of $\zeta_\phi(K,t)$ has been studied in several settings. For $K=\mathbb{C}$, Hinkkanen \cite{Hinkkanen94} proved the rationality of the zeta function obtained by counting all periodic points. Since a complex rational map $\phi\in\mathbb{C}(z)$ of degree at least $2$ has only finitely many nonrepelling periodic cycles, the corresponding $\zeta_\phi(\mathbb{C},t)$  is also rational. Over a complete algebraically closed non-Archimedean field of characteristic $0$, Lee  \cite{Lee15} established the rationality of the zeta function obtained by counting all periodic points. More recently, the authors \cite{Hsia25} proved the rationality of $\zeta_\phi(K,t)$ for subhyperbolic rational maps $\phi\in K(z)$ with compact Julia set.

Here we address a different question. Rather than proving rationality for a fixed class of maps, we determine exactly which functions occur as $\zeta_\phi(\mathbb C_v,t)$ when $\phi$ ranges over polynomials of a fixed degree $d\ge 2$ when $p=0$ or $d<p$. 
Let us fix the terminologies. 
 For a polynomial $\phi\in\mathbb{C}_v[z]$ of degree $d\ge 2$, we say that it is \emph{simple} if its Berkovich Julia set is a singleton, or equivalently, if it has potentially good reduction;  otherwise,  it is  called \emph{non-simple}. Moreover, following Trucco \cite{Trucco14}, we say that $\phi$ is \emph{tame} if the local degree of $\phi$ at any point in $\mathbb{P}^{1,an}$ is not divisible by $p$; otherwise, $\phi$ is called \emph{wild}. In particular,  if $p=0$ or $p>\deg\phi$, then $\phi$ is tame. The tame polynomials form an open (possibly empty in positive residue characteristic) subset in $\mathrm{Poly}_d(\mathbb{C}_v)$, see \cite[Lemma 2.4]{Kiwi22}. 
Let $S_d(\mathbb C_v)$ denote the tame shift locus in the space of degree $d$ polynomials $\operatorname{Poly}_d(\mathbb C_v)$ over $\mathbb{C}_v$, that is, $S_d(\mathbb C_v)$ consists of degree $d$ tame polynomials with all critical points contained in the basin of infinity, and let $\overline{S_d}(\mathbb C_v)$ be the closure of $S_d(\mathbb C_v)$ in  $\operatorname{Poly}_d(\mathbb C_v)$.

The two extremal cases admit particularly simple descriptions.  
\begin{proposition}\label{prop1}
Let $\phi\in\operatorname{Poly}_d(\mathbb C_v)$ be a tame polynomial. Then 
\begin{enumerate}
\item $\phi$ is simple if and only if $\zeta_\phi(\mathbb C_v,t)=1$; 
\item $\phi\in\overline{S_d}(\mathbb C_v)$ if and only if $\zeta_\phi(\mathbb C_v,t)=1/(1-dt)$. 
\end{enumerate}
\end{proposition}

The first case contains no classical repelling periodic points. In the second case, the Julia set is entirely classical and there are no repelling periodic type II cycles, see\cite{Kiwi22}. So in both cases, the numerator in $\zeta_\phi(\mathbb C_v,t)$ is $1$. For polynomials of degree $2$, these two cases exhaust all possibilities.  For higher degrees, we obtain the following classification.

\begin{theorem}\label{thm:zeta}
Let $d\geq 3$, and assume that either $p=0$ or $p>d$. For a formal power series $Z(t)\in\mathbb Q[[t]]$, the following are equivalent:

\begin{enumerate}
\item There exists a non-simple  $\phi\in\operatorname{Poly}_d(\mathbb C_v)\setminus\overline{S_d}(\mathbb C_v)$
such that $Z(t)=\zeta_\phi(\mathbb C_v,t).$
\item There exists an admissible initial datum $\left((d_i)_{i=1}^n, (E_j)_{j=1}^m, (a_j)_{j=1}^m\right)$ of degree $d$ such that
$$Z(t)=\frac{\prod_{j=1}^m\left(1-\delta_jt^{a_j}\right)}{1-dt},$$
where  $\delta_j:=\prod_{b\in E_j}b$. 
\end{enumerate}
\end{theorem}

Indeed, for the forward implication,  the initial datum determined by the  repelling periodic type II cycles of $\phi$. The admissibility of this datum follows from the necessity part of Theorem \ref{thm:intro-realization}, and the displayed expression of $Z(t)$ follows from a fixed-point count. Conversely, given an admissible initial datum, the sufficient part of Theorem \ref{thm:intro-realization} produces a polynomial realizing it, and then the same fixed-point calculation then gives the prescribed zeta function. 

The tameness assumption in Theorem \ref{thm:zeta} cannot simply be removed. In Appendix \ref{sec:transcendental}, we construct a wild hyperbolic polynomial whose corresponding  Artin-Mazur zeta function is not rational.   

\subsection*{Period-degree pairs for rescaling limits}
Our second application concerns rescaling limits of degenerating holomorphic families of complex polynomials. Let
$\{f_t\}_{t\in\mathbb D^\ast}$ be a holomorphic family of complex rational  maps of degree $d$. A moving frame is a holomorphic family of M\"obius transformations
$\{M_t\}_{t\in\mathbb D^\ast}$.
Following Kiwi \cite{Kiwi15}, we say that $\{M_t\}$ is a \emph{rescaling} of period $q$ for $\{f_t\}$ if there exists a rational map $g$ of degree at least $2$ such that
$M_t^{-1}\circ f_t^{\circ q}\circ M_t$ converges to $g$, as $t\to 0$, locally uniformly on $\mathbb P^1(\mathbb C)$ outside a finite set. The least such $q$ is called the \emph{exact period} of the rescaling, and $\deg(g)$ is its \emph{degree}. Two rescalings are \emph{dynamically independent} if their equivalence classes have disjoint forward orbits under the dynamical action on moving frames. 

Each dynamically independent rescaling therefore determines an exact period-degree pair $(q,\deg(g))$. Kiwi interpreted rescalings through the Berkovich dynamics of the induced rational map over the field $\mathbb{L}$ of formal Puiseux series over $\mathbb{C}$. In this formulation, dynamically independent rescalings are represented by distinct periodic type II orbits, and the degree of a rescaling limit is the degree of the first-return tangent map at the corresponding periodic point. This relation was developed systematically by Kiwi \cite{Kiwi15}, who proved, among other results, a general finiteness theorem for dynamically independent rescalings with non-postcritically finite limits. 

Since our realization theorem prescribes both the period of each relevant Berkovich cycle and the degree of its first-return tangent map, it gives an exact description of the possible rescaling data for polynomial families.

\begin{theorem}\label{thm:rescaling}
Let $d\geq 3$. A finite collection of pairs $\left((a_i, \delta_i)\right)_{i=1}^m$ with $a_j\geq1$ and $\delta_j\geq2$
is realized as the period-degree data of pairwise dynamically independent rescaling limits of a degenerating holomorphic family of degree $d$ complex polynomials if and only if there exist integers $(d_i)_{i=1}^n$ with $d_i\ge 2$ and a partition $(E_i)_{i=1}^m$ of  $(d_i)_{i=1}^{n}$ such that $\delta_j=\prod_{b\in E_j}b$
and $\left((d_i)_{i=1}^{n},(E_j)_{j=1}^{m},(a_j)_{j=1}^{m}\right)$ is an admissible initial datum of degree $d$. 
\end{theorem}

 Theorem \ref{thm:intro-realization} produces a polynomial over $\mathbb L$ with repelling type II cycles having the prescribed periods and first-return degrees. Distinct cycles give dynamically independent rescalings. To pass from this non-archimedean polynomial to a holomorphic family, we apply a perturbation. After a base change, the resulting polynomial is induced by a  holomorphic family of complex polynomials. Its associated rescalings have the prescribed period-degree pairs.

\medskip
The paper is organized as follows. Sections \ref{sec:preliminaries} and \ref{subsec:berkovich-polynomial} state the abstract tree-theoretic and
Berkovich polynomial dynamics background. In \S\ref{sec:tree-poly}, we construct a polynomial-like tree map from an
admissible datum. Section~\ref{sec:lifting} establishes the lifting results needed to pass from tree maps to algebraic maps.
Theorem \ref{thm:intro-realization} is proved in \S\ref{sec:proof-realization}, and the two applications are completed in \S\ref{sec:applications-proofs}. In Appendix \ref{sec:transcendental}, we  provide a wild hyperbolic polynomial having non-rational  Artin-Mazur zeta function.

\subsection*{AI usage}
We use ChatGPT 6.1 to do the computations in the Appendix \ref{sec:transcendental} and the editorial work of the manuscript.

\section{Abstract tree maps}\label{sec:preliminaries}
This section covers the abstract tree-theoretic background used in the
realization argument. It includes trees maps, harmonicity and polynomial-like tree maps. Their connection with
non-archimedean polynomial dynamics is recalled in \S\ref{subsec:berkovich-polynomial}.

\subsection{Trees, Tree maps and degree data}

\subsection*{Trees and subdivisions}

A \emph{tree $T$ with legs} is  a connected graph with legs, consisting of a set of vertices $V(T)$, a set of  edges $E(T)$, and a set of legs $L(T)$, such that  the edge subgraph contains no cycles and $E(T)\cup L(T)$ is non-empty. An edge has two endpoints, while a leg has only one endpoint.  A tree is  \emph{finite} if $V(T), E(T)$ and $F(T)$ are finite.  A \emph{rooted tree} is a tree $T$ together with a distinguished vertex $r_T$, called its root. 

A \emph{direction} at  a point $x$ of a tree $T$ is a component of $T\setminus\{x\}$. The set of all directions at $x$ in $T $ is the \emph{tangent space} 
$\operatorname{Tan}_xT$, and 
$\operatorname{val}_T(x):=\#\operatorname{Tan}_xT$ is  the \emph{valence} of $T$ at $x$. A point of valence $1$ is  a \emph{leaf}, and a point of valence at least $3$ is a \emph{branch point}.  We require every leaf and every branch point to belong to $V(T)$. 

Since $T$ has no cycles, any two points $x,y\in T$ are joined by a unique path, denoted by $[x,y]$. We use $]x,y[$, $[x,y[$, and $]x,y]$ for the
corresponding open and half-open paths. A \emph{ray} is either an infinite path or a path terminating in a leg; in particular, a leg is regarded as a
ray with one finite endpoint. Two rays are equivalent if they eventually coincide. An equivalence class of rays is called an \emph{end}, and the set
of ends is denoted by $\mathscr E(T)$. We write
$\widehat T:=T\sqcup\mathscr E(T)$. When $T$ is locally finite, with its natural topology, $\widehat T$ is compact.

A \emph{subdivision}  of a tree $T$ is a tree $T'$ obtained by inserting vertices of valence $2$ into edges or legs. We allows infinitely many inserted vertices, provided that the resulting vertex set, together with edges and legs, define a tree. A subdivision does not change the underlying topological tree or its set of ends. In particular, a tree with infinitely many branch vertices can not be made from  a finite tree by subdivisions.

\subsection*{Tree maps}
Let $T_1$ and $T_2$ be trees. A \emph{tree map} $f:T_1\to T_2$ is a  proper, open and  continuous map such that 
\begin{enumerate}
\item $f(V(T_1))\subseteq V(T_2)$;
\item  $f(e)$ is a path connecting two distinct vertices in $T_2$ for every $e\in E(T_1)$;
\item every ray of $T_1$ maps onto a ray of $T_2$. 
\end{enumerate}
A tree map $f:T_1\to T_2$ is \emph{finite} if it has finite fibers, and  it is \emph{edge-to-edge} if every edge or leg of $T_1$ maps onto a single edge or leg of $T_2$. 

For $x\in V(T_1)$, the image of an edge or leg incident to $x$ determines a direction at $f(x)$. Hence $f$ induces a tangent map
$$D_xf:\operatorname{Tan}_xT_1\to\operatorname{Tan}{f(x)}T_2.$$
It also induces a map $\mathscr E(T_1)\to\mathscr E(T_2)$ and therefore an extension $\widehat f:\widehat{T}_1\to\widehat{T}_2$.
 For a tree self-map $f:T\to T$, its $n$-th iterate is denoted by $f^{\circ n}$.  A point $x\in\widehat{T}$ is \emph{periodic of period $m\ge 1$} under $\widehat{f}$ if
${\widehat f}^{\circ m}(x)=x$
and
${\widehat f}^{\circ j}(x)\neq x$ for $0< j<m$.

\subsection*{Degree data and Riemann-Hurwitz remainder}
A \emph{degree datum} on a tree $T$ is a function
$$\deg:V(T)\sqcup E(T)\sqcup L(T)\to\mathbb Z_{>0}.$$
We write $\deg_x:=\deg(x)$ and call it the \emph{local degree} at $x$. If $\vec v\in\operatorname{Tan}_xT$ is  represented by an edge or leg $e$, its \emph{directional degree} is 
$\deg_{\vec v}:=\deg_e$. 

The degree datum satisfies the \emph{genus-zero local Riemann-Hurwitz inequality} at a vertex $x\in V(T_1)$ if 
$$\sum_{\vec v\in\operatorname{Tan}_xT_1}\bigl(\deg_{\vec v}-1\bigr)\leq2\deg_x-2.$$
In this case, the nonnegative integer
$$R_{\deg}(x):=2\deg_x-2-\sum_{\vec v\in\operatorname{Tan}_xT_1}\bigl(\deg_{\vec v}-1\bigr)$$
is called the \emph{Riemann-Hurwitz remainder} at $x$. 

\begin{definition}\label{def:polynomial type degree}
For  a rooted tree $T$ with root $r_T$ and distinguished ray $[r_T,\infty[$,  a degree datum on $T$ is of \emph{polynomial type} if the following holds:
\begin{enumerate}
\item $\deg_{[r_T,\infty)}[=\deg_{r_T}$; 
\item for every $x\in V(T\setminus[r_T,\infty[)$, $\deg_x<\deg_{r_T}$; 
\item If $e=]x,y[\in E(T)$ is an edge and  $y\in]x,\infty[$, then $\deg_x=\deg_e\le\deg_y$; 
\item if $e\in L(T)$ a leg with endpoint $x\in V(T)$, then $\deg_e\le\deg_x$.
\end{enumerate}
\end{definition}
It follows that the degrees in a polynomial type  degree datum are non-increasing along every path beginning at $r_T$.

\subsection*{Metric realizations}
Let $\Lambda\subseteq\mathbb R$ be an additive subgroup. A \emph{$\Lambda$-metric realization} of a combinatorial tree $T$ is obtained
 by assigning  a length $\ell(e)\in\Lambda_{>0}$ to every  $e\in E(T)$ and by realizing every leg  as a copy of $[0,\infty)$ with $0$ identified with its endpoint. 
Thus  every leg becomes an infinite metric ray. An infinite ray, however, may have  finite total length. Indeed, if
$e_1,e_2,\ldots$ is an infinite edge path satisfying $\sum_{j=1}^{\infty}\ell(e_j)<\infty$, 
then the corresponding path has finite metric length. 

For a tree map $f:T_1\to T_2$ and a degree datum $\deg$ on $T_1$, we simply denote by $(f,\deg):T_1\to T_2$ . Give $T_1$ and $T_2$ metric realizations $\ell_1$ and $\ell_2$. The map is a \emph{metric tree map} if
 its restriction to each edge or leg $e$ is locally affine with constant positive integral slope $\deg_e$. In particular,
 $\ell_2(f(e))=\deg_e\cdot\ell_1(e)$ 
for every  $e\in E(T_1)$.

\subsection*{Finite truncations}
Let $T$ be a  locally finite tree. Given a finite  subtree $\Gamma\subseteq T$, 
the \emph{finite truncation $T'$ of $T$ determined by $\Gamma$} is obtained by retaining $\Gamma$ and,  at each leaf $x$ of $\Gamma$, attaching one leg for every tangent direction in $\operatorname{Tan}_x(T)\setminus\operatorname{Tan}_x(\Gamma)$.

Let $T_1$ and $T_2$ be two finite truncations of a tree $T$, determined by $\Gamma_1$ and $\Gamma_2$ with $\Gamma_1\subseteq \Gamma_2$,  we write
$T_1\preccurlyeq T_2$.  In this case, there is  a canonical bijection $\operatorname{Tan}_x(T_1)\xrightarrow{\sim}\operatorname{Tan}_x(T_2)$ for every $x\in V(T_1)$; moreover, a leg of $T_1$ may be replaced in $T_2$ by a finite subtree ending in new legs.

\begin{definition}\label{def:exhaustion}
An \emph{exhaustion} of $T$ is a sequence of finite truncations
$T_0\preccurlyeq T_1\preccurlyeq T_2\preccurlyeq\cdots$
determined by an increasing sequence of finite  subtrees $\Gamma_0\subseteq \Gamma_1\subseteq\Gamma_2\subseteq\cdots$
such that every vertex and  edge of $T$ is eventually belongs to some  $\Gamma_n$.
\end{definition}

Consider  two exhaustions $\{T_n\}_{n\ge 0}$ and $\{T'_n\}_{n\ge 0}$ for two trees $T$ and $T'$ determined by $\{\Gamma_n\}$ and $\{\Gamma'_n\}$, respectively, and  let $(f_n,\deg_n):T_n\to T'_n$ be tree maps between two corresponding exhaustions. We say the family $\{(f_n,\deg_n)\}$ is \emph{compatible under truncation} if the following conditions hold for every $n$:
\begin{enumerate}
\item $f_n:\Gamma_n\to\Gamma'_n$ is a tree map on $\Gamma_n$; 
\item $f_{n+1}=f_n$ and $\deg_{n+1}=\deg_n$ on $\Gamma_n$; and 
\item $D_xf_{n+1}=D_xf_n$ and $(\deg_{n+1})_{\vec{v}}=(\deg_n)_{\vec{v}}$ for any $x\in V(T_n)$ and any $\vec{v}\in\operatorname{Tan}_xT_n$. 
\end{enumerate}

\subsection{Harmonicity}
For a tree map $(f,\deg):T_1\to T_2$, the \emph{deficiency} at $x\in V(T_1)$ over $\vec{w}\in\operatorname{Tan}_{f(x)}{T_2}$ is
$$\delta_f(x,\vec w):=\deg_x-\sum_{\substack{\vec v\in\operatorname{Tan}_xT_1\\ T_xf(\vec v)=\vec w}} \deg_{\vec v}.$$
The map  $(f,\deg)$ is  \emph{subharmonic} at $x\in V(T_1)$ if $\delta_f(x,\vec w)\ge 0$ for every $\vec{w}\in\operatorname{Tan}_{f(x)}{T_2}$, 
 and \emph{harmonic at $x$} if $\delta_f(x,\vec w)=0$  for every such  $\vec{w}$. We say  $(f,\deg)$ is  \emph{subharmonic} (resp. harmonic) if it is subharmonic (resp. \emph{harmonic}) at every vertices in $V(T_1)$. 
 
If $(f,\deg):T_1\to T_2$ is a finite harmonic edge-to-edge  tree map, its \emph{global degree} can be computed over any vertiex $y\in V(f(T_1))$ or any edge or leg $e\in E(f(T_1))\cup L(f(T_1))$:
$$\deg(f):=\sum_{\substack{x\in V(T_1)\\ f(x)=y}}\deg_{x}=\sum_{\substack{e'\in E(T_1)\cup L(T_1)\\f(e')=e}}\deg_{e'}.$$
Harmonicity implies both the equality of these expressions and their independence of the choices of $y$ and $e$.

Subharmonic tree maps are naturally extended to harmonic one by adding directions of degree one.
\begin{lemma}\label{lem:extension}
  Let $T$ be a locally finite tree, and let   $(F,\deg):T\to T$ be a  subharmonic edge-to-edge tree map with $F(T)\subsetneq T$. Then there exist a locally finite  tree $\widetilde T\supseteq T$ and a harmonic edge-to-edge tree map $(\widetilde F, \widetilde\deg): \widetilde T\to \widetilde T$ such that  
  \begin{enumerate}
  \item  $(\widetilde F, \widetilde\deg)|_T=(F,\deg)$;  and 
  \item $\widetilde\deg=1$ on $\widetilde T\setminus T$; 
   \end{enumerate}
   In particular, the Riemann-Hurwitz remainders $R_{\widetilde\deg}(x)=R_{\deg}(x)$ for any $x\in V(T)$ and $R_{\widetilde\deg}(x)=0$ for any $x\in V(\widetilde T\setminus T)$. 
 \end{lemma}
  \begin{proof}
  Write $T^{(0)}:=T$ and $(F,\deg)=(F^{(0)},\deg^{(0)})$. For $x\in V(T^{(0)})$, and $\vec{w}\in\operatorname{Tan}_{F^{(0)}(x)}{T^{(0)}}$, let $e_{\vec{w}}$ be the edge or the leg  incident to $F^{(0)}(x)$ in the direction $\vec{w}$. Attach to $x$ exactly 
$\delta_f(x,\vec{w})$ new copies of  $e_{\vec{w}}$ and, if $e_{\vec{w}}\in E(T^{(0)})$, give each such copied edge an endpoint distinct from $x$. Doing this process for every $(x,\vec{w})$, we obtain tree denoted by $T^{(1)}$. Then $T^{(0)}\subseteq T^{(1)}$.  Assigning $T^{(1)}\setminus T^{(0)}$ degree $1$ and sending each edge $]x,x'[$ in $T^{(1)}\setminus T^{(0)}$  to the edge $e_{\vec{w}}$ if $]x,x'[$ is a copy of $e_{\vec{w}}$, we obtain an edge-to-edge tree map
$$(F^{(1)}, \deg^{(1)}): T^{(1)}\to T^{(0)}$$
with $(F^{(1)}, \deg^{(1)})|_{T^{(0)}}=(F^{(0)}, \deg^{(0)})$. 
Moreover, the map $(F^{(1)},\deg^{(1)})$ is harmonic at each vertex in $V(T^{(0)})\subseteq V(T^{(1)})$ and subharmonic at  each vertex in $V(T^{(1)})\setminus V(T^{(0)})$.  

Inductively, we obtain a sequence of edge-to-edge tree maps 
$$(F^{(n)},\deg^{(n)}): T^{(n)}\to T^{(n-1)}$$
such that 
\begin{itemize}
\item $T^{(n-1)}\subseteq T^{(n)}$; 
\item $(F^{(n)}, \deg^{(n)})|_{T^{(n-1)}}=(F^{(n-1)}, \deg^{(n-1)})$;
\item $\deg^{(n)}=1$ on $T^{(n)}\setminus T^{(n-1)}$; 
\item $(F^{(n)}, \deg^{(n)})$ is harmonic at each vertex in  $V(T^{(n-1)})$ and subharmonic at at each vertex in  $V(T^{(n)})\setminus V(T^{(n-1)})$. 
\end{itemize}

Now set 
$$\widetilde T=\bigcup_{n\ge 0} T^{(n)}.$$
We obtain a natural edge-to-edge tree map $(\widetilde F, \widetilde\deg):\widetilde T\to \widetilde T$ with $(\widetilde F, \widetilde\deg)|_{F^{(n)}}=(F^{(n)},\deg^{(n)})$ for each $n\ge 0$.
We claim that $(\widetilde F, \widetilde\deg)$ is a desired  tree map. Indeed, for the construction, we have that $\widetilde T$ is locally finite, and that $(\widetilde F, \widetilde\deg)$ is harmonic and the equations on  $R_{\widetilde\deg}(x)$ hold since $\widetilde\deg=1$ on $\widetilde T\setminus T^{(0)}$. 
  \end{proof}

\subsection{Polynomial-like tree maps and full extensions}\label{sec:polynomial-like}
Let $T$ be a local finite tree, and let $(F,\deg):T\to T$ be an edge-to-edge tree self-map. We say that $(F,\deg)$ is a \emph{polynomial-like tree map} if 
\begin{enumerate}
\item $T$ has  a unique isolated end $\infty$; 
\item $T$ has no leaves;
\item $(F,\deg)$ is harmonic with $R_{\deg}(x)\ge 0$ for any $x\in V(T)$; and
\item the grand orbit of any $x\in V(T)$ includes a branch vertex. 
\end{enumerate}

For such a map, we can choose a branch point $r_T\in V(T)$ such that every point in $]r_T,\infty[$ has valance $2$. We regard $r_T$ as the root of $T$. Then $\deg$ is of polynomial-type, and $F(r_T)\in]r_T,\infty[$. Moreover $(F,\deg)$ extends continuously to $(\widehat F, \widehat\deg): \widehat{T}\to \widehat{T}$. We refer to \cite{DeMarco08} for more properties of polynomial-like tree maps. 

Up to scaling,  we can always assign $[r_T, F(r_T)]$ length $1$. Then $(F,\deg)$ becomes to a metric tree map and hence for any $x\in V(T)$, the path $[r_T,x]$ has finite distance. Moreover, possibly taking $\infty$, we can this distance to the ends $\mathscr{E}(T)$ of $T$. Then for a periodic point $x\in \mathscr{E}(T)$ under $\widehat F$, the distance of $[r_T,x]$ is finite if and only if $\widehat F$ has degree at least $2$ on the cycle containing $x$.

For a polynomial-like tree map $(F,\deg):T\to T$, at each $x\in V(T)$ with $R_{\deg}(x)> 0$, we attach a leg to $x$ with degree $R_{\deg}(x)+1$ and add the forward images of these legs with degree $1$. We obtain a natural subharmonic tree map $(F_1,\deg_1):T_1\to T_1$ with  $R_{\deg_1}(x)=0$ for any $x\in V(T_1)$.  Then by Lemma \ref{lem:extension}, we obtain a harmonic tree map $(\widetilde F, \widetilde\deg): \widetilde T\to \widetilde T$ vanishing  $R_{\widetilde\deg}(x)$ at every  $x\in V(\widetilde T)$  and extending $(F,\deg)$. Moreover, by the polynomial-like structure, we can in fact choose $\widetilde T$ so that $\widetilde T\setminus T$ consists of legs, finite of which are incident to a same vertex of $T$, and hence $\widetilde T$ is locally finite. Such a map  $(\widetilde F, \widetilde\deg)$ is called a \emph{full extension} of $(F,\deg)$

For a full extension $(\widetilde F, \widetilde\deg): \widetilde T\to \widetilde T$ of $(F,\deg):T\to T$, let $\widetilde T^{'(0)}$ be  the component of $\widetilde{T}\setminus\{r_T,\widetilde F^{-1}(r_T)\}$ with boundary $\{r_T,\widetilde F^{-1}(r_T)\}$. For $n\ge 0$, set 
$$\widetilde T^{'(n)}:=\bigcup_{-n\le j\le n} \widetilde F^{n}(\widetilde{T}^{'(0)}), \ \ \text{and}\ \ \widetilde T^{(n)}:=\bigcup_{-n\le j\le n+2} \widetilde F^{n}(\widetilde{T}^{'(0)}).$$
Then both $\widetilde T^{'(n)}$ and $\widetilde T^{(n)}$ are  finite trees with $\widetilde T^{'(n)}\subseteq \widetilde T^{'(n+1)}$, $\widetilde T^{(n)}\subseteq \widetilde T^{(n+1)}$, $\widetilde T^{'(n)}\subseteq \widetilde T^{(n)}$ for any $n\ge 0$. Moreover, $\widetilde F(\widetilde T^{'(n)})=\widetilde T^{(n-1)}$ for any $n\ge 1$. Regarded the half-open edges as legs, each of $\widetilde T^{'(0)}$ and $\widetilde T^{(0)}$ has at least $3$ legs, and both $\{\widetilde T^{'(n)}\}_{n\ge 0}$ and $\{\widetilde T^{(n)}\}_{n\ge 0}$ are exhaustions of $\widetilde T$. In particular, the family $\{(\widetilde F,\deg)|_{\widetilde T^{'(n)}}: \widetilde T^{'(n)}\to \widetilde T^{(n-1)}\}_{n\geq1}$ is compatible under truncation.

\section{Berkovich polynomial trees} \label{subsec:berkovich-polynomial}

We recall the facts from Berkovich  dynamics used below. After reviewing polynomial dynamics on
the Berkovich projective line, we describe Trucco trees and the type II cycles. General references include \cite{Baker10,Benedetto19}; for tame polynomial dynamics and the associated tree, we follow \cite{Trucco14}.

\subsection{The Berkovich projective line}
Recall that $\mathbb C_v$ is a complete algebraically closed non-archimedean field with nontrivial absolute value $|\cdot|_v$, and let  $\widetilde{\mathbb C}_v$ be its residue field with characteristic $p\ge 0$.  The Berkovich affine line $\mathbb A^{1, an}_{\mathbb{C}_v}:=\mathbb A^{1, an}$ over $\mathbb C_v$ is the set of multiplicative seminorms on $\mathbb C_v[z]$ extending the given absolute value on $\mathbb C_v$, endowed with the Gal'fund topology. Its one-point compactification is the Berkovich projective line 
$\mathbb P^{1,\mathrm{an}}=\mathbb A^{1,\mathrm{an}}\cup\{\infty\}.$

For $a\in\mathbb C_v$ and $r\geq0$, let $\overline {D}(a,r):=\{z\in\mathbb C_v:|z-a|_v\leq r\}$. It determines the seminorm $P\to \sup_{z\in\overline{D}(a,r)}|P(z)|_v$ for $P\in\mathbb{C}_v[z]$. Write $\xi_{a,r}$ for the corresponding Berkovich point. Then the points of $\mathbb P^{1,an}$ are divided into four types:
 A point is of \emph{type~I} if it is represented by a disk $\overline D(a,r)$ with $r=0$; of \emph{type II} if it is represented by a disk $\overline D(a,r)$ with 
$0<r\in|\mathbb C_v^\times|$;  of \emph{type III} if it is represented by a  disk $\overline D(a,r)$ with $0<r\notin|\mathbb C_v^\times|$; or of f \emph{type IV} if it is represented by a decreasing sequence of disks $\{\overline D(a_i,r_i)\}_{i=1}^\infty$ having empty intersection. Then the set of type I points naturally identified to $\mathbb{P}^1(\mathbb{C}_v)$.

The $\mathbb P^{1,\mathrm{an}}$ is compact, Hausdorff, uniquely path connected and has tree structure. Given $x,y\in\mathbb P^{1,\mathrm{an}}$, we denote by
$[x,y], ]x,y[, [x,y[, ]x,y]$ the corresponding closed, open, and half-open segments. For $x\in\mathbb P^{1,\mathrm{an}}$, the components of $\mathbb P^{1,\mathrm{an}}\setminus\{x\}$ are called the \emph{directions at $x$} and form the \emph{tangent space} $\operatorname{Tan}_x\mathbb P^{1,\mathrm{an}}$ at $x$.  If $\vec v\in\operatorname{Tan}_x\mathbb P^{1,\mathrm{an}}$, we write $D_x(\vec v)$ for the corresponding component. If $y\neq x$, denote by $\vec v_x(y)$ the unique direction at $x$ containing $y$.  In particular, $\vec v_x(\infty)$ denotes the direction from $x$ toward infinity. If $x$ is of type II, then there is a natural identification $\operatorname{Tan}_x\mathbb P^{1,\mathrm{an}}\cong\mathbb P^1(\widetilde{\mathbb C}_v)$. 

The Berkovich hyperbolic space is $\mathbb H^{1,\mathrm{an}}:=\mathbb P^{1,\mathrm{an}}\setminus\mathbb P^1(\mathbb C_v)$. 
It carries a natural path metric $\rho$: for $x=\zeta_{a,r}$ and $y=\zeta_{a,s}$ with $0<r\leq s$, $\rho(x,y)=\log s/r$. 
The distinguished point $\infty$ defines a partial order on $\mathbb A^{1,an}$: we write $x\preceq y$ if $y\in[x,\infty]$, and $x\prec y$ if $y\in]x,\infty]$.  For $x\in\mathbb A^{1,an}$, we denote by $\overline D_x$ the Berkovich closed disk consisting of $x$ together with all directions at $x$ except $\vec{v}_x(\infty)$.

\subsection{Berkovich polynomials dynamics}
Let $f\in\mathbb C_v[z]$ be a polynomial of degree $d\geq2$. It extends continuously to $f:\mathbb P^{1,\mathrm{an}}
\to\mathbb P^{1,\mathrm{an}}$ with $f^{-1}(\infty)=\{\infty\}$ and $\deg_\infty f=d$. At every point $x\in\mathbb P^{1,an}$, it has a  local degree
$\deg_x(f)\geq1$, a tangent map
$$D_xf:\operatorname{Tan}_x\mathbb P^{1,\mathrm{an}}\to\operatorname{Tan}_{f(x)}\mathbb P^{1,\mathrm{an}},$$
and directional degrees $\deg_{\vec v}(f)$ for all $\vec{v}\in \operatorname{Tan}_x\mathbb P^{1,\mathrm{an}}$.  On a sufficiently short segment contained in $D_x(\vec v)$, the map $f$ expands the hyperbolic metric by the factor $\deg_{\vec v}(f)$.

These degrees satisfy the harmonicity identity 
\begin{equation}\label{eq:berkovich-harmonicity}
\deg_x(f)=\sum_{\substack{\vec v\in\operatorname{Tan}_x\mathbb P^{1,an}\\ T_xf(\vec v)=\vec w}}\deg_{\vec v}(f),
\end{equation}
for every $\vec w\in\operatorname{Tan}_{f(x)}\mathbb P^{1,\mathrm{an}}$. 
If $x$ is of type~II, then, after choosing coordinates, $D_xf$ is represented by a rational map over $\widetilde{\mathbb C}_v$ of degree $\deg_x(f)$. 

The classical critical set and the ramification locus of $f$ are
$$\operatorname{Crit}(f):=\{c\in\mathbb C_v:f'(c)=0\}\ \ \text{and}\ \ \mathcal R(f):=\left\{x\in\mathbb P^{1,\mathrm{an}}:\deg_x(f)\geq2\right\},$$
respectively. Following Trucco \cite{Trucco14}, we call $f$ \emph{tame} if $\mathcal R(f)$ is a locally finite tree. If  $p>0$, this is equivalent to $p\nmid\deg_x(f)$ for every $x\in\mathbb P^{1,an}$. Every polynomial of degree $d$ is tame when $p=0$ or $p>d$. 

The \emph{filled Julia set} of $f$ is
$$\mathcal K(f):=\left\{x\in\mathbb A^{1,\mathrm{an}}:\{f^{\circ n}(x)\}_{n\geq0}\text{ is bounded}\right\}.$$
Its complement is the basin of infinity 
$$\mathcal B_\infty(f):=\mathbb A^{1,\mathrm{an}}\setminus\mathcal K(f)=\{x:f^{\circ n}(x)\to\infty\}.$$
The Berkovich Julia set is
$$\mathcal J(f):=\partial\mathcal K(f),$$
and the Fatou set is its complement in $\mathbb P^{1,\mathrm{an}}$. The set $\mathcal J(f)$ is nonempty, compact, and totally invariant.

Let $\mathcal{O}$ be a cycle of $f$ with $|\mathcal{O}|=n\ge 1$, and let $x$ be a periodic point in $\mathcal{O}$. In the case that $x$ is of type I, it is called \emph{repelling} if
$|(f^{\circ n})'(x)|_v>1$.  In the case that $x$ is of type II, it is called \emph{repelling} if $\deg_{\mathcal{O}}(f):=\deg_x\bigl(f^{\circ n}\bigr)\geq2$.  A periodic point is repelling if and only if it is contained in $\mathcal J(f)$.

A polynomial $f$ is called \emph{simple} if $\mathcal J(f)$ consists of a single point; otherwise, it is called \emph{nonsimple}.  Simplicity is equivalent to having a potential good reduction; equivalently, there is a point $x\in\mathbb H^{1,\mathrm{an}}$ fixed by $f$ with $\deg_x(f)=\deg f$. In this case, $\mathcal J(f)=\{x\}$ and $x$ is of type II.

\subsection{Trucco trees and type II cycles}

Assume from now on that $f$ is tame. Its ramification locus is determined completely by the classical critical points:
$$\mathcal R(f)=\operatorname{Hull}\bigl(\operatorname{Crit}(f)\cup\{\infty\}\bigr),$$
see \cite[Proposition 2.1]{Trucco14}. 
Moreover, the local degree  is obtained by adding the classical critical multiplicities below a Berkovich point. 

\begin{lemma} \cite[Propositions~2.6 and~2.8]{Trucco14}\label{prop:trucco-local-degree}
For every $x\in\mathbb A^{1,\mathrm{an}}$,
$$\deg_x(f)-1=\sum_{c\in\overline{D}_x\cap\operatorname{Crit}(f)}\bigl(\deg_c(f)-1\bigr).$$
\end{lemma}
We state some basic properties of the action of polynomials. 

\begin{lemma}\cite[Remarks 2.1, 2.3 and Lemma 2.5]{Trucco14}\label{cor:polynomial-ray-properties}
For $x,y\in\mathbb A^{1,\mathrm{an}}$,  the following hold:
\begin{enumerate}
\item $f$ maps $[x,\infty]$ homeomorphically onto  $[f(x),\infty]$; 
\item  $D_xf\bigl(\vec v_x(\infty)\bigr)=\vec v_{f(x)}(\infty)$ and $\deg_{\vec v_x(\infty)}(f)=\deg_x(f)$; 
\item If $x\preceq y$, then $\deg_x(f)\leq\deg_y(f)$; and 
\item on every open segment on which the local degree is constant, $f$ is linear with slope equal to that degree.
\end{enumerate}
\end{lemma}

Now suppose that $f$ is nonsimple.  Let $\overline{D}_0$ be the smallest Berkovich closed disk containing $\mathcal K(f)$, and let
$r_f\in\mathbb A^{1,\mathrm{an}}$ be the  corresponding type II point. Equivalently, $r_f$ is the least point, with respect to $\preceq$, lying above every point of $\mathcal J(f)$. It is the \emph{level-zero dynamical point} of $f$.

For $n\geq0$, set $\mathcal L_n(f):=f^{-n}(r_f)$. 
For each $x\in\mathcal J(f)$, the segment $[x,r_f]$ contains a unique point $L_n(x)\in\mathcal L_n(f)$.
 The sequence $r_f=L_0(x)\succ L_1(x)\succ L_2(x)\succ\cdots$
converges to $x$ and is called the \emph{dynamical sequence} of $x$. The branch points of
$\operatorname{Hull}(\mathcal J(f))$ lie in the grand orbits of finitely many points determined by the escaping classical critical points. Inserting these grand orbits into every dynamical sequence produces a sequence 
 $r_f=G_0(x)\succ G_1(x)\succ G_2(x)\succ\cdots$
of $[r_f,x]$, called the \emph{geometric sequence} of $x$. The local degree of $f$ is constant on every interval $[G_{n+1}(x),G_n(x)[$. 
For more details, see \cite[Sections 3 and  4]{Trucco14}.

The \emph{Trucco tree} of $f$ is
$$\mathcal T_f:=\operatorname{Hull}\bigl(\mathcal J(f)\cup\{\infty\}\bigr)\setminus(\mathcal J(f)\cup\{\infty\})=\bigcup_{n\geq0}\operatorname{Hull}\bigl(\mathcal L_n(f)\bigr)\cup[r_f,\infty[.$$
We regard $\mathcal T_f$ as rooted at  $r_f$, with distinguished ray $[r_f,\infty]$. 
The geometric sequences give
$\mathcal T_f$ a natural tree structure for which
$ f:\mathcal T_f\longrightarrow\mathcal T_f$ 
is a metric polynomial-like tree map, and the slope on each edge is the local degree at any interior point of that edge.

The ends of $\mathcal T_f$ in $\mathbb{A}^{1,an}$ coincides to $\mathcal J(f)$.  The following result describes the nonclassical part of $\mathcal J(f)$. 

\begin{proposition}\cite[Propositions 2.12, 2.14, Lemma 2.15 and Remark 4.4]{Trucco14}\label{prop:nonclassical-julia}
Let $f\in\mathbb C_v[z]$ be a nonsimple tame polynomial of degree $d\geq2$. Then: 
\begin{enumerate}
\item $\mathcal B_\infty(f)\cap \operatorname{Crit}(f)\not=\emptyset$;
\item  $]x,\infty]\cap \mathcal J(f)=\emptyset$ for every $x\in \mathcal J(f)$; 
\item each periodic cycle in $\mathcal J(f)\setminus\mathbb P^1(\mathbb C_v)$ is repelling and of type II; and 
\item there are at most $d-2$ cycles in $\mathcal J(f)\setminus\mathbb P^1(\mathbb C_v)$.
\end{enumerate} 
\end{proposition}

\section{Combinatorial realization of admissible data}\label{sec:tree-poly}

The purpose of this section is to establish the combinatorial part of the
proof of Theorem \ref{thm:intro-realization}. More precisely, we prove that
every admissible initial datum of degree $d$ is realized by a polynomial-like
tree map of degree $d$. The precise statement is given in
\S\ref{sec:tree-thm}. The main part is to construct a finite combinatorial model (see \S\ref{sec:partial}) carrying
the prescribed periodic and local degree data in \S\ref{sec:construction}. This model is generally only
subharmonic, and we therefore refer to it as a partial polynomial-like tree map.
Then, in \S\ref{sec:proof-poly}, using Lemma \ref{lem:extension}, we fill its harmonicity defects and obtain the required polynomial-like tree map.

\subsection{Polynomial-like tree map realization theorem}\label{sec:tree-thm}
We first specify  the realization for a polynomial-like tree map to an initial datum.

\begin{definition}
Let $\mathcal{D}:=\left((d_i)_{i=1}^n, (E_j)_{j=1}^m, (a_j)_{j=1}^m\right)$ be an initial datum of degree $d$. A polynomial-like tree map 
$F:T\to T$ of degree $d$
is said to \emph{realize $\mathcal{D}$} if the induced map $\widehat F:\widehat T\to\widehat T$ has exact $m$ periodic cycles at finite distance from $r_T$, denoted by $\mathcal{O}_1,\ldots,\mathcal{O}_m$, such that,  for every $1\leq i\leq m$,
 \begin{enumerate}
 \item  $\mathcal{O}_i$ has exact period $a_i$; and 
 \item  the multiset of non-trivial degrees occurring along $\mathcal{O}_i$ is   precisely $E_i$. 
\end{enumerate}
\end{definition}

The main result of this section is the following. 
 
 \begin{theorem}\label{thm:poly-like thm}
 For every admissible  initial datum $\mathcal{D}$ of degree $d$,  
there exists a polynomial-like tree map 
 $F:T\to T$ of degree $d$ 
that realizes $\mathcal{D}$. Moreover,  $T$ may be chosen so that every end, except $\infty$, 
at infinite distance from the root has degree $1$.
 \end{theorem}

The remainder of this section is devoted to the proof of Theorem \ref{thm:poly-like thm}. The key step, shown in  \S\ref{sec:construction}, is to realize the datum on a finite model defined in \S\ref{sec:partial}.

\subsection{Partial polynomial-like tree maps}\label{sec:partial}
In this subsection, we introduce the finite model named partial polynomial-like tree map. Recall from Definition \ref{def:polynomial type degree} for degree datum of polynomial type.
\begin{definition}\label{def:partial}
A tree map $(F,\deg):T\to T$ is a \emph{partial polynomial-like tree map of degree $d\ge 2$} if the following hold:
 \begin{enumerate}
 \item  $T$ has an distinguished ray $]r_T,\infty[$ with $\mathrm{Val}_T(x)=2$ for any vertex $x\in V(]r_T,\infty[)$, and $T\setminus]r_T,\infty[$ is a finite tree with no legs;
 \item $F(r_T)\in ]r_T,\infty[$;
 \item if $e=]x_1,x_2[\in E(T)$ with  $\mathrm{Val}_T(x_1)\ge 2$ and $\mathrm{Val}_T(x_2)\ge 2$, then $F(e)\in E(T)$; 
 \item the grand orbit of every non-leaf vertex contains a vertex of valence at least $3$ or the root $r_T$;
 \item $\deg$ is of polynomial type with $\deg_{[r_T,\infty[}F=d$; and 
 \item  $(F,\deg)$ is subharmonic and the Riemann-Hurwitz remainder $R_{\deg}(x)\ge 0$ for any $x\in V(T)$; 
 \end{enumerate}
  \end{definition}

There are two principal distinctions between partial polynomial-like tree maps and polynomial-like tree maps. First, a partial polynomial-like tree map is subharmonic, whereas a polynomial-like tree map is harmonic. Second, away from the distinguished ray, the underlying tree of a partial polynomial-like tree map is finite and has leaves, whereas that of a polynomial-like tree map is infinite and has no leaves. In our applications, the leaves of the partial tree encode the periodic cycles that lie at finite distance from the root.

  We now state some basic properties for  partial polynomial-like tree maps.
  \begin{lemma}\label{lem:basic-partial}
Let   $(F,\deg):T\to T$ be a partial polynomial-like tree map. Then the following hold:
\begin{enumerate}
\item For any $x\in[r_T,\infty[$, $F(x)\in ]x,\infty[$.
\item For every $x\in V(T)$, $F([x,\infty[)=[F(x),\infty[$, and $\deg_{\vec{v}_x(\infty)}=\deg_x$. 
\item For any $x\in V(T)$, if $\mathrm{Val}_T(x)\ge 2$,  then $\mathrm{Val}_T(F(x))\ge 2$. 
\item If $x\in V(T)$ satisfies $F(x)=x$, then $x$ is a leaf. 
\end{enumerate}
  \end{lemma}
  \begin{proof}
 Write the vertices of $[r_T,\infty[$ as $v_0=r_T,y_1,y_2,\ldots$ with $y_{j+1}\in]y_j,\infty[$.
 Since the degree datum is of polynomial type, we have  $\deg_{y_j}F=\deg_{]y_j,y_{j+1}[}F=d$. Note that $y_j$ has exactly two directions, each of degree $d$, for $j\ge 1$. The subharmonicity at $y_j$  implies that these two directions cannot have the same image under the tangent map. Thus  $F([r_T,\infty[)$ is an infinite ray beginning at $F(r_T)$. Since $T\setminus]r_T,\infty[$ is finite and has no legs, $\infty$ is the unique infinite end of $T$. It follows that
$F([r_T,\infty[)=[F(r_T),\infty[$.

 Write $F(r_T)=y_N$ for some $N\geq1$. Since $\mathrm{Val}_T(r_T)\ge 2$   and $\mathrm{Val}_T(y_j)=2$ for $j\ge 1$, 
by Definition \ref{def:partial} (3), we conclude that $F(y_j)=y_{N+j}$ for $j\ge 0$. 
Therefore $F(x)\in]x,\infty[$ and hence statement (1) holds.

For statement (2). Let $x\in V(T)$, and consider the ray $[x,\infty[$.  Since the degree datum is of polynomial type, we have $\deg_{\vec{v}_x(\infty)}=\deg_x$,  subharmonicity implies that $F(]x,\infty[)$  is an infinite ray beginning at $F(x)$, and hence $F([x,\infty[)=[F(x),\infty[$.

For statement  (3), let $x\in V(T)$ be a vertex with $\operatorname{Val}_T(x)\geq2$. Suppose by contradiction that $F(x)$ is a leaf. Then $F(x)$ has only one tangent direction which is the direction toward $\infty$. By statement (2), the direction $\vec v_x(\infty)$ maps to this direction and has degree $\deg_xF$. Since $x$ has another direction $\vec u\neq\vec v_x(\infty)$ with $\deg_{\vec u}F\geq1$, subharmonicity gives
$$\deg_xF\geq\deg_{\vec v_x(\infty)}F+\deg_{\vec u}F>\deg_xF,$$
which is impossible. Therefore $F(x)$ is not a leaf, and hence $\operatorname{Val}_T(F(x))\geq2$. 

Finally,  let $x\in V(T)$ be a vertex with  $F(x)=x$. Then by statement (1),  $x\notin[r_T,\infty]$. Suppose on the contrary that $x$ is not a leaf. Let
$x=x_0,x_1,\ldots,x_s=r_T$ be the consecutive vertices on the path $[x,r_T]$. Note that every $x_j$ has valence at least $2$. Then each edge
$e_j:=]x_j,x_{j+1}[, 0\le j\le s-1$ maps to a single edge.
Since $F(x_0)=x_0$, by statement (2), we have that  $F(e_0)=e_0$. Hence $F(x_1)=x_1$.  Repeating the same argument inductively gives
$F(x_j)=x_j, 0\le j\le s$. In particular, $F(r_T)=r_T$, contradicting $F(r_T)\in]r_T,\infty[$ in Definition \ref{def:partial} (2). Thus statement (4) holds.
\end{proof}

    It is natural to encode the prescribed periodic cycles directly on the
leaves of trees for partial polynomial-like tree maps. So we take the following definition. 
  
  \begin{definition}\label{def:realize}
Let $\mathcal{D}:=\left((d_i)_{i=1}^n, (E_i)_{i=1}^m, (a_i)_{i=1}^m\right)$ be an initial datum of degree $d$. A partial polynomial-like tree map 
$(F,\deg):T\to T$ of degree $d$
 is said to \emph{realizes $\mathcal{D}$} if 
 \begin{enumerate}
 \item the tree $T\setminus ]r_T,\infty[$ is finite having exactly $\sum_{i=1}^m a_i$ leaves, and these admit a partition $(A_i)_{i=1}^m$ with  $|A_i|=a_i$ for $1\le i\le m$; and 
\item  $F$ permutes the leaves in $T\setminus ]r_T,\infty[$ satisfying that each $A_i$ is a single periodic orbit of exact period $a_i$, and the multiset of non-trivial degrees occurring along $A_i$ is  precisely $E_i$. 
\end{enumerate}
  \end{definition}
  
In the setting of Definition \ref{def:realize}, we may regard the elements of the multiset $E_i$ as labeling elements in a subset of $A_i$, with each occurrence $b\in E_i$ assigned to a  point $x\in A_i$ satisfying $\deg_x=b$.
  
  \subsection{Construction of partial polynomial-like tree maps}\label{sec:construction}
  
  We now divide the construction according to whether the prescribed cycles
are all fixed or at least one of them has period greater than one. Recall from
Definition \ref{def:admissible} for an admissible initial datum of degree $d$
$$\mathcal{D}:=\left((d_i)_{i=1}^n, (E_i)_{i=1}^m, (a_i)_{i=1}^m\right).$$ 
We say $\mathcal{D}$  is \emph{non-trivial} if $a_i\ge 2$ for at least one $i$; otherwise we say $\mathcal{D}$ is \emph{trivial}. Observe that if $\mathcal{D}$ is trivial, then $n=m$.

To ease notations, we introduce notation that records the leaves lying below a vertex or in a specified direction. For a vertex $x\in V(T)$ and a direction $\vec{v}\in\operatorname{Tan}_x(T)$ of a tree $T$,  let $\partial_x(T)\subseteq V(T)$ be the set of leaves contained  in the component  of $T\setminus ]x,\infty[$ that contains $x$, and let $\partial_{\vec{v}}(T)\subseteq V(T)$ be the set of leaves contained  in the direction $\vec{v}$.

\subsection*{The trivial case} 
 Since every prescribed cycle is fixed, the entire datum can be placed on a star-shaped tree.
\begin{proposition}\label{prop:trivial}
For every trivial admissible  initial datum of degree $d$
$$\mathcal{D}:=((d_i)_{i=1}^n, (E_i)_{i=1}^n, (a_i)_{i=1}^n),$$
 there exists a partial polynomial-like tree map $(F,\deg): T\to T$  realizing  $\mathcal{D}$ such that 
\begin{enumerate}
\item $T\setminus ]r_T,\infty[$ is a finite tree with exact $n$ edges and $n$ leaves; and 
\item $\mathrm{Val}_{T}(r_T)=n+1$; 
  \end{enumerate}
  \end{proposition}
  \begin{proof}
  
  Consider  a rooted  tree $T$ with root $r$ and a distinguished ray $[r, \infty[$ such that 
\begin{itemize}
\item the distinguished ray $[r, \infty[$ has vertices $y_0=r,y_1,y_2,\cdots$ with $y_{k+1}\in]y_k,\infty[$;  
\item $|V(T\setminus]r,\infty[)|=n+1$, $|E(T\setminus]r,\infty[)|=n$ and $|L(T\setminus]r,\infty[)|=0$; 
\end{itemize} 
Then $T$ satisfies statements (1) (2), and Definition \ref{def:partial} (1) . 

Define  $F:T\to T$  on vertices of $T$ by 
\begin{itemize}
\item $F(y_j)=y_{j+1}$ for $j\ge 0$;
\item $F(x)=x$ for any $x\in V(T\setminus[r,\infty[)$. 
\end{itemize}
Then define $F$ on every edge $]x,y[$ so that $F$ maps $]x,y[$ to the path $]F(x),F(y)[$. It follows that  $F$ satisfies Definition \ref{def:partial} $(2), (3)$, and $(4)$. 

We now define the degree function $\deg$ on $T$. Since the leaves of $T\setminus]r,\infty[)$ are one-to-one to $(d_i)_{i=1}^n$, we can naturally assign a leaf $x\in V(T\setminus]r,\infty[))$  an integer $d_x$ in  $(d_i)_{i=1}^n$. We then set $\deg$ by
\begin{itemize}
\item $\deg_{]r,\infty[}=\deg_r=d$;
\item $\deg_{]r,x]}=\deg_{x}$ for any leaf $x\in V(T\setminus]r,\infty[)$. 
\end{itemize}
Then $(F, \deg)$ satisfies  Definition \ref{def:partial} $(5)$ and $(6)$. Indeed, $(F, \deg)$ is harmonic at any vertex in $]r,\infty[$, and subharmonic at any vertex in $V(T\setminus [r,\infty[)$. At $r_T$, the subharmonicity follows from the triviality assumption which implies that $\sum_{i=1}^nd_i\le d$. Moreover, Riemann-Hurwitz remainder $R_{\deg}(x)=0$ for any $x\in V(]r,\infty[)$ and $R_{\deg}(x)>0$ for any $x\in V(T\setminus ]r,\infty[)$.

Thus $(F, \deg):T\to T$ is a desired partial polynomial-like tree map. 
 \end{proof}

\subsection*{The nontrivial case} 
 When the datum is nontrivial, the model must also encode cycles of length greater than one. The required construction is summarized in the following theorem.

  \begin{theorem}\label{thm:maintree}
For every non-trivial admissible  initial datum of degree $d$
$$\mathcal{D}:=((d_i)_{i=1}^n, (E_i)_{i=1}^m, (a_i)_{i=1}^m),$$  there exists a degree $d$ partial polynomial-like tree map $(F,\deg): T\to T$   achieving  $\mathcal{D}$ such that the following holds:
\begin{enumerate}
\item $\mathrm{Val}_T(r_T)=3$, and $(F, \deg)$ is harmonic at $r_T$.
 \item For every $x\in V(T\setminus[r_T,\infty[)$ with $F(x)\not=r_T$, 
 $$\deg_x-1 =\sum_{z\in\partial_x(T)}(\deg_z -1), $$
 where  $\deg_z=d_i$ if the leaf $z$ corresponds to some $d_i\in \cup_{j=1}^m E_j$, and $\deg_z=1$ if otherwise.
     \item There exists a path  $[r_T,x]$ with $\mathrm{Val}_T(x)=1$ such that $\deg_{x}\ge 2$ and $F(x_1)=x_2$ for any edge $]x_1,x_2[$ of  $[r_T,x]$ satisfying  $x_1\in ]x_2,x[$. 
      \item Suppose that $T\setminus]r_T,\infty[$ contains no leaves fixed by $F$. If $[r_T,x]$ is a path satisfying {\rm(3)} and having the maximal possible number of vertices among all such paths, then  $F(]x_1,x[)\cap]F(x_1),x[=\emptyset$ for the edge $]x_1,x[\in E(T)$ incident to $x$. 
         \end{enumerate}
\end{theorem}

The proof treats the cycles of period greater than one and the fixed cycles in two stages. We first construct the non-fixed cycles one at a time.
 We then adjoin the fixed cycles one at a time while preserving the previously realized cycles and their local-degree data.

For an  initial  datum $\mathcal{D}=((d_i)_{i=1}^n, (E_i)_{i=1}^m, (a_i)_{i=1}^m)$, let  
$$M_\mathcal{D}=\#\{i: a_i=1\},\ \ \text{and}\ \ N_\mathcal{D}=\#\{i: a_i\ge 2\}.$$
Then  $M_\mathcal{D}\ge 0$ and $N_\mathcal{D}\ge 1$ for a non-trivial $\mathcal{D}$. We establish Theorem~\ref{thm:maintree} by two successive
inductions. Proposition~\ref{prop:M=0} treats the case with no fixed cycles by
induction on $N_\mathcal{D}$; Proposition~\ref{prop:M>0} then adds the fixed
cycles by induction on $M_\mathcal{D}$.

\begin{proposition}\label{prop:M=0}
For any non-trivial admissible initial datum $\mathcal{D}$ of degree $d$ with $M_\mathcal{D}=0$ and  $N_D\ge 1$, the conclusion of Theorem \ref{thm:maintree} holds.
\end{proposition}

\begin{proof}
We proceed the argument by induction on $N_\mathcal{D}$.  

\textbf{Base case:} $N_\mathcal{D}=1$. In this case,  
$$\mathcal{D}=\left((d_i)_{i=1}^n, E_1, a_1\right),\ \ \text{and} \ \ E_1=\{d_1,d_2,\cdots, d_n\}$$ 
where $a_1\ge n$.   After reindexing, we can assume that $d_1\ge d_2\ge\cdots\ge d_n$. 

Consider  a rooted  tree $T$ with root $r=x_0=y_0$ and a distinguished ray $[r, \infty[$ such that 
\begin{itemize}
\item the distinguished ray $[r, \infty[$ has vertices $y_0,y_1,y_2,\cdots$ with $y_{k+1}\in]y_k,\infty[$;  
\item $|V(T\setminus]r,\infty[)|=2a_1+1$, $|E(T\setminus]r,\infty[)|=2a_1$, and $|L(T\setminus]r,\infty[)|=0$; 
\item $T$ contain a finite path containing vertices $x_0,x_1,\cdots,x_{a_1-1}$ of $T$;
\item there is a path, consisting of two edges $[x_0,w_1]$ and $[w_1,\xi_0]$, incident to $x_0$ with $w_1$ not in the direction of $x_1$ at $r$
\item for each $1\le j\le a_1-1$, there is an edge $e_j:=[x_j,\xi_j]$ incident to $x_j$ with $\xi_j\not=x_{j+1}$;
\end{itemize} 
Then  $\mathrm{Val}_T(r_T)=3$, and the leaves of $T\setminus]r_T,\infty[$ are exact $\xi_0,\ldots,\xi_{a_1-1}$. Moreover, $T\setminus]r,\infty[)$ is a finite tree, and satisfies  Definition \ref{def:partial} (1). 

Define $F$ on vertices and legs of $T$ by 
\begin{itemize}
\item $F(y_j)=y_{j+1}$ for $j\ge 0$;
\item $F(w_1)=x_0$;
\item $F(x_j)=x_{j-1}$ and $F(\xi_j)=\xi_{j-1}$  for $1\le j\le a_1-1$;
\item $F(\xi_0)=\xi_{a_1-1}$;
\end{itemize}
Then define $F$ on every edge $]x,y[$ so that $F$ maps $]x,y[$ to the path $]F(x),F(y)[$. Hence the map $F:T\to T$ satisfies Definition \ref{def:partial} $(2), (3)$ and $(4)$.

We now define the degree function $\deg$ on $T$. Set 
$$\delta_j:=
\begin{cases}
d_{a_1-j}\ \ &\text{if}\ \ a_1-n\le j\le a_1-1,\\
1\ \ &\text{if}\ \ 0\le j< a_1-n,
\end{cases}$$
and note that 
$$\sum_{j=1}^n(d_j-1)=\sum_{j=0}^{a_1-1}(\delta_j-1).$$
We also denote 
$$\Delta:=d-\left(\sum_{i=1}^n(d_i-1)+2\right)\ge 0.$$
We set $\deg$ by
\begin{itemize}
\item $\deg_{]r,\infty[}=\deg_r=d$;
\item $\deg_{]r,w_1[}=\deg_{w_1}=\Delta+\delta_0$;
\item $\deg_{]w_1,\xi_0[}=\delta_0$; 
\item $\deg_{e_j}=\deg_{\xi_j}=\delta_j$ for $0\le j\le a_1-1$;
\item $\deg_{]x_j,x_{j-1}[}=\deg_{x_j}=1+\sum_{i=j}^{a_1-1}(\delta_i-1)$ for $1\le j\le a_1-1$.
\end{itemize}
Thus $\deg_x-1=\sum_{z\in\partial_x(T)}(\deg_z -1)$ for any $x\in V(T\setminus ]r,\infty[)$. It follows that  Theorem \ref{thm:maintree}  (2) holds.

Note that  the degree is nondecreasing toward $\infty$. Thus $\deg$ is of polynomial type with $\deg_{[r_T,\infty[}F=d$. Hence  $(F,\deg)$ satisfies Definition \ref{def:partial} $(5)$ . We now verify subharmonicity. At the root $r$, the directions containing $x_1$ and $w_1$ are the only directions that map to the  direction at $y_1$ containing $r$. Their degrees satisfy
$$\deg_{]r,x_1[}+\deg_{]r,w_1[}=1+\sum_{j=1}^{a_1-1}(\delta_j-1)+\Delta+\delta_0=\sum_{j=1}^n(d_j-1)+2+\Delta=\deg_r.$$
Note that the distinguished direction maps to the distinguished direction with degree $d$ at $r$. We conclude that $(F,\deg)$ is harmonic at $r$, and hence Theorem \ref{thm:maintree}  (1) holds. 

At every $x_j$ with $1\le j\le a_1-1$, the directions toward $\infty$, along $]x_j,\xi_j[$, and along $]x_j,x_{j+1}[$ (when exist) have pairwise distinct tangent images, and each direction has degree  at most $\deg_{x_j}$. Thus $(F,\deg)$ is subharmonic at $x_j$.  At every $\xi_j$ with $0\le j\le a_1-1$, there is a unique direction in $\operatorname{Tan}_{\xi_j}T$ which has $\deg_{\xi_j}$ and maps to a direction at $F(\xi_j)$. Thus $(F,\deg)$ is subharmonic at $\xi_j$. At $w_1$, the direction toward $\infty$ maps to the direction at $r$ toward $\infty$ with degree $\deg_{w_1}$, and the direction along $]w_1,\xi_0[$ maps to the direction at $r$ along $]r,x_1[$ with degree $\delta_0$. Since $\deg_{w_1}=\Delta+\delta_0$, we have that $(F,\deg)$ is subharmonic at $w_1$. Therefore, $(T,\deg)$ is subharmonic.

Moreover, observe that Riemann-Hurwitz remainder $R_{\deg}(x)=0$ for any non-leaf vertices $x\in V(T)\setminus\{r\}$,  $R_{\deg}(r)>0$ and $R_{\deg}(x)>0$ for any leaf $x\in V(T\setminus ]r,\infty[)$. Thus  $(F,\deg)$ satisfies  Definition \ref{def:partial} $(5)$. 

We now have that  $(F,\deg): T\to T$   is a degree $d$ partial polynomial-like tree map  realizing  $\mathcal{D}$ and satisfying Theorem \ref{thm:maintree}  $(1)$ and $(2)$. We now check Theorem \ref{thm:maintree}  $(3)$ and $(4)$. 
Consider the path $R_T:=[r,\xi_{a_1-1}]$. Note that $\deg_{\xi_{a_1-1}}=\d_1\ge 2$ and that the vertices in $R_T$ are $x_0,x_1,\cdots,x_{a_1-1},\xi_{a_1-1}$. Thus Theorem \ref{thm:maintree}  (3) holds for $(F,\deg)$. Among all rays satisfying Theorem \ref{thm:maintree}  (3), the path $R_T$ has the largest number of vertices. Note that 
$F(]x_{a_1-1},\xi_{a_1-1}[)=]x_{a_1-2},\xi_{a_1-2}[$ and $]F(x_{a_1-1}),x_{a_1-1}[=]x_{a_1-2},x_{a_1-1}[$. We have that
$$F(]x_{a_1-1},\xi_{a_1-1}[)\cap]F(x_{a_1-1}),x_{a_1-1}[=\emptyset.$$
Also note that $\operatorname{Tan}_{x_{a_1-1}} T$ contains exact $2$ directions. 
If $R_T$ is the unique ray satisfying Theorem \ref{thm:maintree}  (3), then Theorem \ref{thm:maintree}  (4) holds for $F$. If $R_T$ is not the unique ray satisfying Theorem \ref{thm:maintree} (3) and having largest number of vertices among all such rays, then the other ray satisfying these properties  must be $[r,\xi_0]$,  in which case $a_1=2$. Note that 
$F(]w_1,\xi_0[)=]r,\xi_{a_1-1}[$ and $]F(w_1),w_1[=]r,w_1[$. We have that
$$F(]w_1,\xi_0[)\cap]F(w_1),w_1[=\emptyset.$$
Also note that $\operatorname{Tan}_{w_1} T$ contains exact $2$ directions. 
Thus Theorem \ref{thm:maintree} (4) also holds.  This completes the base case.

\textbf{Induction step:} Assume that the  conclusion holds for any non-trivial admissible initial datum  $\mathcal{D'}$ with  $M_\mathcal{D'}=0$ and $N_\mathcal{D'}=N\ge 1$. 
Let  
$$\mathcal{D}=\left((d_i)_{i=1}^n,  (E_i)_{i=1}^m, (a_i)_{i=1}^m)\right)$$
 be a  non-trivial admissible initial datum of degree $d$ with  $M_\mathcal{D}=0$ and $N_\mathcal{D}=N+1$. After reindexing, we write 
 $$E_1=\{d_1,d_2,\cdots,d_s\},\ \ d_1\ge d_2\ge\cdots\ge d_s, \ \ a_1\ge s,$$
 and denote 
$$ D_s:=\sum_{j=1}^s(d_j-1).$$
 Since $M_\mathcal{D}=0$, we have $a_1\ge 2$.  Removing the first block gives the non-trivial admissible datum of degree $d-D_s$ 
 $$\mathcal{D}'=\left((d_i)_{i=s+1}^n, (E_i)_{i=2}^m, (a_i)_{i=2}^m)\right)$$ 
 for which $M_\mathcal{D'}=0$ and $N_\mathcal{D'}=N$. 
 
 Let $(T,F,\deg)$ be given by the induction hypothesis for $\mathcal{D}'$, together with a path $[r_T,\eta_\ast]$ satisfying Theorem \ref{thm:maintree} (4) for $\mathcal{D}'$. Then $\eta_\ast\in V(T)$ is a leaf, and let $[\eta_0,\eta_\ast]$  be the unique  edge incident to $\eta_\ast$. Since $\deg$ is of polynomial type, by Theorem \ref{thm:maintree} (3) for $\mathcal{D}'$, we have 
 $$\deg_{\eta_0}\ge\deg_{\eta_\ast} \ge 2, \ \ \text{and}\ \ F(\eta_0)\in]\eta_0,\infty[.$$
 Let $\vec{v}$ be the direction at $F(\eta_0)$ containing $\eta_0$ and let $\vec{u}$ be the direction at $\eta_0$ containing $\eta_\ast$. Then by Theorem \ref{thm:maintree} (4) for $\mathcal{D}'$, we have 
 $$\vec{v}\notin D_{\eta_0}F(\operatorname{Tan}_{\eta_0}(T)).$$

 We now construct $\widetilde T$ obtained from $T$ by
 \begin{itemize}
  \item $|V(\widetilde T)|=|V(T)|+2a_1-1$, $|E(\widetilde T)|=|E(T)|+2a_1-1$ and $|L(\widetilde T)|=|L(T)|$;
 \item $\widetilde T\setminus T$ contain a finite path, containing vertices $\eta_0,\eta_1,\cdots,\eta_{a_1-1}$, incident to $\eta_0$;
 \item for each $0\le j\le a_1-1$, there is an edge $e_j:=]\eta_j,\xi_j[$ incident to $\eta_j$ with a leaf $\xi_j\not=\eta_{j+1}$;
 \end{itemize}
 We extend $F$ to a map $\widetilde F:\widetilde T\to\widetilde T$ by 
  \begin{itemize}
  \item on $T$, $\widetilde F=F$;
  \item  for each $1\le j\le a_1-1$, $\widetilde{F}(\eta_j)=\eta_{j-1}$, and  $\widetilde{F}(\xi_j)=\xi_{j-1}$;
    \item  $\widetilde{F}(\xi_0)=\xi_{a_1-1}$; 
    \item every edge $]z_1,z_2[$ of $\widetilde T$ maps to the path $]\widetilde T(z_1),\widetilde T(z_2)[$.
   \end{itemize}
    We extend $\deg$ to a degree function  $\widetilde\deg$ by 
     \begin{itemize}
  \item on $T\setminus[\eta_0,\infty[$, $\widetilde\deg=\deg$;
  \item for $z\in V([\eta_0,\infty[)$ and $e\in E(]\eta_0,\infty[)$, $\widetilde\deg_z=\deg_z+D_s$ and $\widetilde\deg_e=\deg_e+D_s$;
  \item $\widetilde\deg_{e_j}=\widetilde\deg_{\xi_j}=\widetilde\delta_j$ for $0\le j\le a_1-1$;
\item $\widetilde\deg_{]\eta_j,\eta_{j-1}[}=\widetilde\deg_{\eta_j}=1+\sum_{i=j}^{a_1-1}(\delta_i-1)$ for $1\le j\le a_1-1$;
  \end{itemize}
  where $$\delta_j:=
\begin{cases}
d_{a_1-j}\ \ &\text{if}\ \ a_1-s\le j\le a_1-1,\\
1\ \ &\text{if}\ \ 0\le j< a_1-s.
\end{cases}$$

It follows immediately that Definition \ref{def:partial} $(1)-(4) $ hold for $\widetilde F: \widetilde T\to \widetilde T$. Note that $\widetilde\deg$ remains of polynomial type, and that
$$\widetilde\deg_{[r_T,\infty[}=\deg_{[r_T,\infty[}+D_s=(d-D_s)+D_s=d.$$
Then  $(\widetilde F, \widetilde\deg)$ satisfies Definition \ref{def:partial} $(5)$. 

 We now check subharmonicity. At a vertex in $V(T\setminus[\eta_0,\infty[)\subseteq V(\widetilde T\setminus[\eta_0,\infty[)$, the subharmonicity holds since both tangent maps and degrees are unchanged. At a vertex in $z\in ]\eta_0,\infty[$,  exactly one direction contains $\widetilde T\setminus T$. The degree of that direction and $\deg_z$ both increase by $D_s$, so the subharmonicity holds at $z$. At $\eta_0$, note that $\operatorname{Tan}_{\eta_0}\widetilde T$ contains exact $4$ directions and $D_{\eta_0}\widetilde F(\operatorname{Tan}_{\eta_0}\widetilde T)$ contains exact $3$ directions, and that the directions at $\eta_0$ containing $\xi_0$ and $\eta_1$ map to same direction. The degrees satisfies 
$$\widetilde\deg_{]\eta_0,\xi_0[}+\widetilde\deg_{]\eta_0,\eta_1[}=\left(\sum_{j=1}^{a_1-1}(\delta_j-1)+1\right)+\delta_0=D_s+2\le D_s+\deg_{\eta_0}=\widetilde\deg_{\eta_0},$$
$$\widetilde\deg_{]\eta_0,\eta_\ast[}=\deg_{\eta_0}<\widetilde\deg_{\eta_0},$$
and 
$$\widetilde\deg_{]\eta_0,\widetilde F(\eta_0)[}=\deg_{\eta_0}+D_s=\widetilde\deg_{\eta_0}.$$
Thus $(\widetilde F, \widetilde\deg)$ is subharmonic at $\eta_0$. 

At every $\eta_j$ with $1\le j\le a_1-1$, the directions toward $\infty$, along $]\eta_j,\xi_j[$, and along $]\eta_j,\eta_{j+1}[$ (if exists) have pairwise distinct tangent images, and each has degree at most $\widetilde\deg_{\eta_j}$. Hence $(\widetilde F,\widetilde\deg)$ is subharmonic at $\eta_j$. 
At every $\xi_j$ with $1\le j\le a_1-1$, there is a unique  direction in $\operatorname{Tan}_{\xi_j}\widetilde T$ which has degree $\widetilde\deg_{\xi_j}$ and maps to a direction at $\widetilde F(\xi_j)$, Thus $(\widetilde F,\widetilde \deg)$ is subharmonic at $\xi_j$. Thus $(\widetilde F,\widetilde\deg)$ is subharmonic. 

Moreover, observe that Riemann-Hurwitz remainders $R_{\widetilde\deg}(x)=R_{\deg}(x)$ for any $x\in V(T)\subseteq V(\widetilde T)$, $R_{\deg}(\beta_j)=0$ for $1\le j\le a_1-1$, and $R_{\deg}(\xi_j)>0$ for $0\le j\le a_1-1$. Thus  $(\widetilde F, \widetilde\deg)$ satisfies  Definition \ref{def:partial} $(6)$. 

We now have that  $(\widetilde F,\widetilde\deg): \widetilde T\to \widetilde T$ is  a  partial polynomial-like tree map  realizing  $\mathcal{D}$ of degree $d$ and satisfying Theorem \ref{thm:maintree}  (1)  and (2). We now check Theorem \ref{thm:maintree}  (3) and (4).  Note that the path $[r_T,\xi_{a_1-1}]$ satisfies Theorem \ref{thm:maintree} (3). Since $a_1\ge 2$ and $[r_T,\beta_\ast]$ is a path having the largest number of vertices among the paths in $T$ satisfying Theorem \ref{thm:maintree}  (3), we conclude that  $[r_T,x_{a_1-1}]$ is the unique ray having the largest number of vertices among the paths in $\widetilde T$ satisfying Theorem \ref{thm:maintree}  (3). Note that 
$\widetilde F(]\eta_{a_1-1},\xi_{a_1-1}[)=]\eta_{a_1-2},\xi_{a_1-2}[$ and $]\widetilde F(\eta_{a_1-1}),\eta_{a_1-1}[=]\eta_{a_1-2},\eta_{a_1-1}[$. We have that
$$\widetilde F(]\eta_{a_1-1},\xi_{a_1-1}[)\cap]\widetilde F(\eta_{a_1-1}),\eta_{a_1-1}[=\emptyset.$$
Hence Theorem \ref{thm:maintree}  (4) holds for $(\widetilde F,\widetilde\deg)$. This completes the proof.
\end{proof}

  Proposition~\ref{prop:M=0} supplies the initial case for the second induction. We now adjoin the prescribed fixed cycles one at a time while preserving the previously realized cycles and their local-degree data, although the degrees on certain vertices and edges of the existing tree may increase.
  
\begin{proposition}\label{prop:M>0}
For any non-trivial admissible initial datum $\mathcal{D}$ of degree $d$ with $M_\mathcal{D}\ge 0$ and  $N_\mathcal{D}\ge 1$, the conclusion of Theorem \ref{thm:maintree} holds.
\end{proposition}

\begin{proof}
We argue by induction on $M_\mathcal{D}$.
By Proposition \ref{prop:M=0}, the conclusion holds for any non-trivial  admissible initial datum $\mathcal{D}$ of any degree at least $2$ with $M_\mathcal{D}=0$ and  $N_\mathcal{D}\ge 1$. Now we assume that the conclusion holds for any non-trivial admissible  initial data $\mathcal{D}'$ with $M_\mathcal{D'}=M\ge 0$ and  $N_\mathcal{D'}=N\ge 1$. Let 
$$\mathcal{D}=\left((d_i)_{i=1}^n, (E_i)_{i=1}^m, (a_i)_{i=1}^m)\right)$$
 be a  non-trivial admissible initial datum of degree $d$ with  $M_\mathcal{D}=M+1$ and $N_\mathcal{D}=N$. After reindexing, we can assume that 
 $$a_m=1,\ \ \ E_m=\{d_n\}.$$
 Removing the last block, we get
 $$\mathcal{D}'=\left((d_i)_{i=1}^{n-1}, (E_i)_{i=1}^{m-1}, (a_i)_{i=1}^{m-1})\right),$$ 
which is  an admissible initial  datum of degree $ d-d_n+1$. Indeed, since  
$$\sum_{\substack{1\le i\le m\\ a_i=1}}\prod_{b\in E_i} b\le d,$$
we have that 
$$\sum_{\substack{1\le i\le m-1\\ a_i=1}}\prod_{b\in E_i} b\le d-d_n<d-d_n+1.$$
Moreover,  $M_\mathcal{D'}=M$ and $N_\mathcal{D'}=N$. 

 By the induction hypothesis, $\mathcal{D'}$ is realized by a partial polynomial-like tree map $(F, \deg): T\to T$ satisfying  Theorem \ref{thm:maintree} $(1)-(4)$. Let $r$ be the root of $T$ and let $q_1,q_2\in V(T)$  be the  vertices such that $F(q_1)=F(q_2)=r$. Note that 
$$\sum_{\substack{z\in \partial_{q_1}(T)\\ F(z)=z}}\deg_z+\sum_{\substack{z\in \partial_{q_2}(T)\\ F(z)=z}}\deg_z\le d-d_n<d-d_n+1=\deg_r=\deg_{q_1}+\deg_{q_2},$$
where the last equality follows from  Theorem \ref{thm:maintree} $(1)$ for $(F,\deg)$.
Then there is $\alpha\in\{q_1,q_2\}$ such that 
 \begin{equation}\label{equ1}
 \sum_{\substack{z\in \partial_\alpha(T)\\ F(z)=z}}\deg_z<\deg_\alpha. 
 \end{equation}

For any $x\in V(T)$ with $F(x)\in]x,\infty[$, we let $\vec{v}_x\in\operatorname{Tan}_{F(x)}T$ be the direction containing $x$ and denote
$$\Delta(\vec{v}_x):=\sum_{\substack{\vec{u}\in \operatorname{Tan}_xT\\ T_x F(\vec{u})=\vec{v}_x}}\deg_{\vec{u}}.$$
By the subharmonicity of $(F,\deg)$, we have $\Delta(\vec{v}_x)\le\deg_x$. 

Define $X$ be the set of vertices $x\in V(T)$ that are contained in the direction $\vec{v}_\alpha$ and satisfy
$$F(x)\in]x, \infty[ \ \ \text{and}\ \ \sum_{\substack{z\in \partial_x(T)\\ F(z)=z}}\deg_z<\deg_x.$$
Noting that $F(\alpha)=r\in]\alpha,\infty[$, by \eqref{equ1}, we have that $\alpha\in X$. Moreover,  $z\not\in X$ for any $z\in\partial_r(T)$ since $F(z)\notin]z,\infty[$. Since $V(T\setminus]r,\infty[)$ is finite, we let $\beta\in X$ be a point such that $x\not\in X$ for any $x\in V(T)$ with $]\beta,x[\cap]\beta,\infty[=\emptyset$.

We claim that either $\Delta(\vec{v}_\beta)<\deg_\beta$ or there exists $\vec{u}_\beta\in \operatorname{Tan}_{\beta}(T)$ containing no fixed leaf such that $T_\beta(\vec{u}_\beta)=\vec{v}_\beta$. Indeed, suppose  by contradiction that $\Delta(\vec{v}_\beta)=\deg_\beta$  and each $\vec{u}\in \operatorname{Tan}_{\beta}(T)$ with $T_\beta(\vec{u})=\vec{v}_\beta$ has a fixed leaf. The choice of $\beta$ implies that 
$$\sum_{\substack{z\in\partial_{\vec{u}}(T)\\ F(z)=z}}\deg_z=\deg_{\vec{u}},$$
and hence 
$$\deg_\beta=\Delta(\vec{v}_\beta)=\sum_{\substack{\vec{u}\in \operatorname{Tan}_{\beta}(T)\\ T_\beta(\vec{u})=\vec{v}_\beta}}\sum_{\substack{z\in \partial_{\vec{u}}(T)\\ F(z)=z}}\deg_z\le\sum_{\substack{z\in\partial_\beta(T)\\ F(z)=z}}\deg_z,$$
which is a contradiction. 

We now proceed the argument in two cases:

\textbf{Case 1:} $\Delta(\vec{v}_\beta)<\deg_\beta$.  In this case, $\Delta_\beta(\vec{v})\le\deg_\beta-1$. We now add a new edge $]\beta,\xi[$ incident to $\beta$, followed by a leaf $\xi$, to $T$  to form a tree $\widetilde{T}$. Then  $]\beta,\xi]$ is not contained in any direction in $\operatorname{Tan}_{\beta}T$. We extend $(F,\deg)$ to $(\widetilde F, \widetilde\deg)$ with $\widetilde F: \widetilde{T}\to \widetilde{T}$ by 
\begin{itemize}
\item on $T$, $\widetilde F= F$;
\item $F(\xi)=\xi$ and $F(]\beta,\xi[)=]F(\beta),\xi[$;
\item on $T\setminus[\beta,\infty[$, $\deg=\widetilde\deg$;
\item  For $z\in V([\beta,\infty[)$ and $e\in E([\beta,\infty[)$, $\widetilde\deg_z=\deg_z+(d_n-1)$ and $\widetilde\deg_e=\deg_e+(d_n-1)$; 
\item $\deg_{]\beta,\xi[}=\deg_{\xi}=d_n$.
\end{itemize}

Observe that $(\widetilde F, \widetilde\deg)$ is a desired partial polynomial map once we show  $(\widetilde F, \widetilde\deg)$ satisfies Definition \ref{def:partial}  (6).   We now check subharmonicity for $(\widetilde F, \widetilde\deg)$.
 At $\beta$, the new direction of $]\beta,\xi[$  maps to $\vec{v}_\beta$, and therefore
 $$\sum_{\substack{\vec{u}\in \operatorname{Tan}_{\beta}T\\ T_\beta\widetilde F(\vec{u})=\vec{v}_\beta}}\widetilde\deg_{\vec{u}}=\Delta_\beta(\vec{v}_\beta)+d_n\le\deg_\beta-1+d_n=\widetilde\deg_\beta.$$ 
 Moreover, all other directional degree inequalities at $\beta$ are unchanged on the left-hand side and have larger right-hand side. Thus $(\widetilde F, \widetilde\deg)$ is subharmonic  at $\beta$.  At any $x\in V(]\beta,\infty[)$, there is no new tangent direction and the degree of the direction containing $\beta$ and the degree at $x$ increase, both by $d_n-1$. Thus the subharmonicity at $x$ is preserved. At $\xi$, note that $\operatorname{Tan}_{\xi}(\widetilde T)$ contains a unique direction which has degree $\deg_\xi$ and is fixed by $T_\xi F$. We have that $(\widetilde F, \widetilde\deg)$ is harmonic at $\xi$.  At any vertex $x\in V(\widetilde T\setminus[\xi,\infty[)$, the subharmonic is preserved from that for $(F,\deg)$. For the Riemann-Hurwitz remainders, we have  $R_{\widetilde\deg}(x)=R_{\deg}(x)$ for any $x\in V(T)\subseteq V(\widetilde T)$, and $R_{\deg}(\xi)>0$. Thus  $(\widetilde F, \widetilde\deg)$ satisfies Definition \ref{def:partial} $(6)$.

\textbf{Case 2:} $\Delta(\vec{v}_\beta)=\deg_\beta$. In this case, as aforementioned, there exists $\vec{u}_\beta\in \operatorname{Tan}_{\beta}(T)$ such that $T_\beta(\vec{u}_\beta)=\vec{v}_\beta$ and any leaf in $\vec{u}_\beta$ is  not fixed by $F$.  Let $Y$ be the set of points $z$ in the direction $\vec{u}_\beta$ such that $F(z)\in[z,F(\beta)[$. Since $T_\beta(\vec{u}_\beta)=\vec{v}_\beta$, the set $Y$ contains points sufficiently close to $\eta$ in the direction $\vec{u}_\beta$. 
 Observe that $Y$ contains no leaves of $T$. Indeed, if $Y$ contains a leaf $x'\in V(T)$, then $F(x')=x'$, contradicting  the fact that there is no fixed leaf in the direction $\vec{u}_\beta$. Thus there is a point $\widehat\beta$ in $Y$ such that $z\not\in Y$ for any point $z\in T$ with $]z,\widehat\beta[\cap]\widehat\beta,\beta[=\emptyset$. Moreover, since $Y$ contains no leaves of $T$, we have that $\widehat\eta$ is not a leaf, and hence $F(\widehat\eta)\not=\widehat\eta$ by Lemma \ref{lem:basic-partial} (4). It follows that 
 $$F(\widehat\eta)\in]\widehat\eta,F(\eta)]\subseteq]\widehat\eta,\infty[.$$ 
 
 After subdivision, regard $\widehat\eta$  as a vertex. We claim that 
 $$\vec{v}_{\widehat\eta}\not\in T_{\widehat\eta}F(\operatorname{Tan}_{\widehat\eta}T).$$
 If a direction at $\widehat\eta$ maps to $\vec{v}_{\widehat\eta}$, then  this direction is a direction not toward to $\infty$ by Lemma \ref{lem:basic-partial} (2) and every sufficiently close point $z_0$ in this direction would satisfy $F(z_0)\in [z_0, F(\widehat\eta)]\subseteq [z_0,F(\beta)]$, contradicting the choice of $\widehat\eta$.  It follows that the $\mathrm{Val}_T(F(\widehat\eta))\ge 3$, which implies that $F(\widehat\eta)\in V(T)$.

We add a new edge $]\widehat\beta,\xi[$ incident to $\widehat\beta$, followed by a leaf $\xi$, to $T$ to form a tree $\widetilde{T}$. Then  $]\widehat\beta,\xi]$ is not contained in any direction in $\operatorname{Tan}_{\widehat\beta}T$. We extend $(F,\deg)$ to $(\widetilde F, \widetilde\deg)$ with $\widetilde F: \widetilde{T}\to \widetilde{T}$ by 
\begin{itemize}
\item on $T$, $\widetilde F= F$;
\item $F(\xi)=\xi$, and $F(]\widehat\beta,\xi[)=]F(\widehat\beta),\xi[$;
\item on $T\setminus[\widehat\beta,\infty[$, $\deg=\widetilde\deg$;
\item  for $z\in V([\widehat\beta,\infty[)$ and $e\in E([\widehat\beta,\infty[)$, $\widetilde\deg_z=\deg_z+(d_n-1)$ and $\widetilde\deg_e=\deg_e+(d_n-1)$; 
\item $\deg_{]\widehat\beta,\xi[}=\deg_{\xi}=d_n$.
\end{itemize}

Observe again that $(\widetilde F, \widetilde\deg)$ is a desired partial polynomial map once we establish Definition \ref{def:partial} (6) for  $(\widetilde F, \widetilde\deg)$.  We now check subharmonicity for $(\widetilde F, \widetilde\deg)$.
 At $\widehat\beta$, the new direction of $]\widehat\beta,\xi[$ is the only direction mapping to $\vec{v}_{\widehat\beta}$, and therefore
$$\sum_{\substack{\vec{u}\in \operatorname{Tan}_{\widehat\beta}\widetilde T\\ T_{\widehat\beta}\widetilde F(\vec{u})=\vec{v}_{\widehat\beta}}}\widetilde\deg_{\vec{u}}=d_n\le\deg_{\widehat\beta}+{d_n-1}=\widetilde\deg_{\widehat\beta},$$
where the inequality follows immediately from $\deg_{\widehat\beta}\ge 1$. Moreover, all other directional degree inequalities at $\widetilde\beta$ are unchanged on the left-hand side and have larger right-hand side. Thus $(\widetilde F, \widetilde\deg)$ is subharmonic  at $\widetilde\beta$.  At any $x\in V(]\widetilde\beta,\infty[)$, there is no new tangent direction and the degree of the direction containing $\widetilde\beta$ and the degree at $x$ increase, both by $d_n-1$. Thus the subharmonicity at $x$ is preserved. At $\xi$, note that $\operatorname{Tan}_{\xi}(\widetilde T)$ contains a unique direction which has degree $\deg_\xi$ and is fixed by $T_\xi F$. We have that  $(\widetilde F, \widetilde\deg)$ is harmonic  at $\xi$.  At any vertex in $V(\widetilde T\setminus[\gamma_\xi,\infty[)$, the subharmonic is preserved from that for $(F,\deg)$. Thus $(\widetilde F, \widetilde\deg)$ is subharmonicity. Moreover,  for the Riemann-Hurwitz remainders, we have  $R_{\widetilde\deg}(x)=R_{\deg}(x)$ for any $x\in V(T)\cup\{\widehat\eta\}\subseteq V(\widetilde T)$, and $R_{\deg}(\xi)>0$. Thus  $(\widetilde F, \widetilde\deg)$ satisfies  Definition \ref{def:partial} $(6)$. 
\end{proof}

  \subsection{Proof of Theorem \ref{thm:poly-like thm}}\label{sec:proof-poly}
 We now pass from the finite model to a polynomial-like tree map by applying the degree-one harmonic extension of Lemma~\ref{lem:extension}.
  \begin{proof}[Proof of Theorem \ref{thm:poly-like thm}]
By Proposition \ref{prop:trivial} and Theorem~\ref{thm:maintree}, let $(F,\deg): T\to T$ be a partial polynomial-tree map realizing $\mathcal{D}$.   Set  
$$V_\infty=\bigcup_{j\geq0}F^{-j}(V(T)).$$
Then the accumulation points of $V_\infty$ coincides to the leaves of $T$. We subdivide $T$ at the points of $V_\infty$ and delete its leaves.  Denote the resulting tree by $T'$. The map $(F,\deg)$ induces an edge-to-edge  tree map 
$$(F',\deg'): T'\to T'.$$
Subharmonicity and the non-negativity of Riemann-Hurwitz remainder $R_{\deg'}$are preserved under this subdivision and leaf deletion. 

Applying Lemma \ref{lem:extension} to $(F',\deg')$, we obtain a harmonic edge-to-edge tree map $(\widetilde F, \widetilde\deg): \widetilde T\to \widetilde T$ on a locally finite tree $\widetilde T\supseteq T$ such that  $(\widetilde F, \widetilde\deg)|_{T'}=(F',\deg')$, $\widetilde\deg=1$ on $\widetilde T\setminus T'$;  and $R_{\widetilde\deg}(x)\ge 0$ for any $x\in V(\widetilde T)$. Thus $(\widetilde F, \widetilde\deg)$ is a polynomial-like tree map. Moreover,  any periodic point in $\overline{\widetilde T}\setminus\overline{T'}$ has degree $1$ and infinite distance to $r_T$. It follows that  $(\widetilde F, \widetilde\deg)$ realizes $\mathcal{D}$ and any ray in $\widetilde T\setminus]r_{\widetilde T},\infty[$ with infinite length eventually has degree $1$. 
\end{proof}

\section{Lifting harmonic tree maps}\label{sec:lifting}
In this section, we establish the algebraic ingredient needed in the proof of Theorem \ref{thm:intro-realization}.   Our approach builds on the lifting theory developed in \cite{Amini15,Amini15II}. Since the present paper deals exclusively with trees, we first formulate the relevant notions in this setting in \S\ref{sec:complexes} and \S\ref{sec:Hurwitz}. We then lift maps on infinite trees in \S\ref{sec:ps}. Recall that $\mathbb{C}_v$ is an algebraically closed, complete non-archimedean field with $\Lambda:=|\mathbb C_v^{\times}|\subseteq\mathbb R$, and that $\widetilde{\mathbb{C}}_v$ is the residue field  of $\mathbb C_v$  with $p:=\operatorname{Char} \widetilde{\mathbb{C}}_v\geq 0$.


\subsection{Triangulated curves and metrized complexes}\label{sec:complexes}

For a $\mathbb C_v$-curve $X$, we denote  its Berkovich analytification $X^{\mathrm{an}}$. A generalized open annulus  in $X^{\mathrm{an}}$ is either an ordinary open annulus or a punctured open ball.

\begin{definition}
A \emph{triangulated punctured $\mathbb C_v$-curve} is a triple $(X,V\cup D)$, where 

\begin{enumerate}
\item $X$ is a smooth, proper, connected curve over $\mathbb C_v$;
\item $D\subseteq X(\mathbb C_v)$ is a finite set, whose elements are called \emph{punctures};
\item $V\subseteq X^{\mathrm{an}}\setminus D$ is a finite set of type II points such that
$X^{\mathrm{an}}\setminus(V\cup D)$ is a disjoint union of open balls and finitely many generalized open annuli, and the points of $D$ lie in distinct connected components of $X^{\mathrm{an}}\setminus V$.
\end{enumerate}
\end{definition}

The \emph{skeleton} of a triangulated punctured $\mathbb C_v$-curve $(X,V\cup D)$ is the subset
$\Sigma(X,V\cup D)\subseteq X^{\mathrm{an}}$ 
 obtained by adjoining to $V$ the canonical skeleta of the generalized open annular components of $ X^{\mathrm{an}}\setminus(V\cup D)$. 
Ordinary open annuli contribute edges, whereas punctured open balls associated with points of $D$ contribute legs

\begin{definition}
A \emph{$\Lambda$-metrized complex of $\widetilde{\mathbb{C}}_v$-curves over a finite tree}
$$\mathcal C=\bigl(T,\{C_x\}_{x\in V(T)},\{\operatorname{red}_x\}_{x\in V(T)}\bigr)$$
 consists of the following data:
\begin{enumerate}
\item a finite $\Lambda$-metric tree $T$ equipped with a degree datum;
\item for every  vertex $x\in V(T)$, a smooth, proper, connected $\widetilde{\mathbb{C}}_v$-curve $C_x$;
\item for every vertex $x$, an injective marking map
$$\operatorname{red}_x:\operatorname{Tan}_x(T)\to C_x(\widetilde{\mathbb{C}}_v).$$
\end{enumerate}
\end{definition}

For $\vec v\in\operatorname{Tan}_x(T)$,  the point $\operatorname{red}_x(\vec v)$ is called the \emph{marked point corresponding to $\vec v$}.
Since $T$ is a tree, the genus of $\mathcal C$ is
$$g(\mathcal C)=\sum_{x\in V(T)}g(C_x).$$
The metrized complex $\mathcal C$ is said to have \emph{genus zero} if $g(\mathcal C)=0$.  Since $\widetilde{\mathbb{C}}_v$ is algebraically closed, this is equivalent to $C_x\cong\mathbb P^1_{\widetilde{\mathbb{C}}_v}$ for every $x\in V(T)$.

Let  $(X,V\cup D)$ be a  triangulated punctured curve whose skeleton $\Sigma(X,V\cup D)$ is a tree.  Then $(X,V\cup D)$ determines an associated metrized complex  $\mathcal C(X,V\cup D)$ whose underlying metric tree is $\Sigma(X,V\cup D)$.   For each $x\in V$, the associated vertex curve $C_x$ is the residue curve, and the reduction map assigns to each tangent direction of the skeleton at $x$ a distinct marked point of $C_x$, giving an injection
$$\operatorname{red}_x:\operatorname{Tan}_x\Sigma(X,V\cup D)\to C_x.$$
If  $X\cong\mathbb P^1_{\mathbb{C}_v}$, then $\Sigma(X,V\cup D)$ is a metric tree, and $C_x\cong\mathbb P^1_{\widetilde{\mathbb{C}}_v}$ for each $x\in V$; consequently, $\mathcal C(X,V\cup D)$ is a genus-zero metrized complex over a tree.

Conversely, for a metrized complex $\mathcal C$, there is a triangulated punctured curve whose  associated metrized complex  is isomorphic to $\mathcal C$: 

\begin{proposition}(\cite[Theorem 3.24]{Amini15})\label{prop:exist-curve}
Let $\mathcal C$ be a $\Lambda$-metrized complex of $\widetilde{\mathbb{C}}_v$-curves over a finite tree. There exists a triangulated punctured curve $(X, V\cup D)$ such that $\mathcal C(X,V\cup D)$ is isomorphic to $\mathcal C$.
\end{proposition}
Here, an \emph{isomorphism} between two $\Lambda$-metrized complexes consists of a bijective  isometry between their underlying metric graphs, mapping vertices to vertices, edge-to-edge and legs to legs, together with isomorphisms between the corresponding vertex curves that preserve the marked points associated with tangent directions. 

\begin{definition}
Let $\mathcal C'$ and $\mathcal C$ be metrized complexes with underlying metric trees $T'$ and $T$. A \emph{finite harmonic morphism}
$$\boldsymbol\varphi:\mathcal C'\to\mathcal C$$
consists of 
\begin{enumerate}
\item a finite harmonic tree map $\varphi:T'\to T;$
\item for every vertex $x\in V(T')$, a finite morphism
$$\overline\varphi_x: C'_x\to C_{\varphi(x)}$$
of degree $\deg_x(\varphi)$;
\end{enumerate}
such that, for every $\vec v\in\operatorname{Tan}_x(T')$, 
 one has
$$\overline\varphi_x(\operatorname{red}_x(\vec v))=\operatorname{red}_{\varphi(x)}(T_x\varphi(\vec v))$$
 and
 $$\deg_{\operatorname{red}_x(\vec v)}(\overline\varphi_x)=\deg_{\vec v}(\varphi).$$ 
If in addition either  $p=0$, or $p\nmid \deg_x(\varphi)$ and $p\nmid \deg_{\vec v}(\varphi)$  for every $x\in V(T')$ and every $\vec v\in\operatorname{Tan}_x(T')$ when $p>0$, we say $\boldsymbol\varphi$ is a \emph{tame finite harmonic morphism} between metrized complexes $\mathcal C'$ and $\mathcal C$. 
\end{definition}

 For two triangulated punctured $\mathbb{C}_v$-curves $(X',V'\cup D')$ and $(X,V\cup D)$,  a finite morphism
$f:X'\to X$ is said to be \emph{compatible with the triangulations} if $D'=f^{-1}(D), V'=(f^{\mathrm{an}})^{-1}(V),$
and $\Sigma(X',V'\cup D')=(f^{\mathrm{an}})^{-1}\bigl(\Sigma(X,V\cup D)\bigr).$
In this case, the restriction of $f^{\mathrm{an}}$ to the skeleta is a finite harmonic tree map.
\begin{definition}
Let $\boldsymbol\varphi:\mathcal C'\to\mathcal C$ be a harmonic morphism of metrized complexes of $k$-curves over trees. A \emph{lift} of $\boldsymbol\varphi$ consists of triangulated punctured  $\mathbb{C}_v$-curves $(X',V'\cup D')$ and $(X,V\cup D)$ with tree skeletons, a finite morphism
$f:X'\to X$ compatible with the triangulations,  and isomorphisms $\mathcal C(X',V'\cup D')\to\mathcal C'$
and $\mathcal C(X,V\cup D)\to\mathcal C$
under which the harmonic morphism $\mathcal C(X',V'\cup D')\to\mathcal C(X,V\cup D)$ induced by $f$ agrees with $\boldsymbol\varphi$.
\end{definition}

An \emph{$X$-isomorphism} between two finite morphisms $h_1:Y_1\to X $ and $h_2:Y_2\to X$ of  triangulated punctured curve is an isomorphism $\theta:Y_1\to Y_2$   such that $h_2\circ\theta=h_1$. 
\begin{proposition}(\cite[Theorem 1.3 and Proposition 7.15]{Amini15})\label{prop:finite}
Let $\boldsymbol\varphi:\mathcal C'\to\mathcal C$ be a tame harmonic morphism of metrized complexes of $\widetilde{\mathbb{C}}_v$-curves over finite trees and vanishes Riemann-Hurwitz remainder at any vertex, and let $(X, V\cup D)$ be a triangulated punctured $\mathbb C_v$-curve such that $\mathcal{C}(X, V\cup D)$ is isomorphic to $\mathcal C$. Then  the set of $X$-isomorphism classes of lifts of $\boldsymbol\varphi$ is nonempty and finite. 
\end{proposition}

We can also define lifts for tree maps. 
 
 \begin{definition}\label{def:lift-tree-map}
Let $\varphi:T'\to T$ be a finite harmonic morphism of finite $\Lambda$-metric trees. A \emph{lift} of $\varphi$ consists of triangulated punctured $\mathbb{C}_v$-curves
$(X',V'\cup D')$ and $(X,V\cup D)$, a finite morphism $f:X'\to X$ compatible with the triangulations, and isometries $\iota':\Sigma(X',V'\cup D')\to T'$ and $\iota:\Sigma(X,V\cup D)\to T$, such that
$$\iota\circ f^{\mathrm{an}}\big|_{\Sigma(X',V'\cup D')}=\varphi\circ\iota',$$
\end{definition}
If $f:X'\to X$ is a lift of a harmonic morphism  $\boldsymbol\varphi$ of metrized complexes over trees, then $f$ is a lift of the underlying tree  map $\varphi$ of $\boldsymbol\varphi$. Moreover, if a source leg $e'$ maps to a target leg $e$ under  $\varphi$ , then the corresponding punctures $a'\in D'$ and $a\in D$ satisfy $f(a')=a$ and $\deg_{a'}(f)=\deg_{e'}(\varphi)$.

\begin{definition}\label{def:simultaneous-lift}
Let $T_0'\preccurlyeq T_1'\preccurlyeq T_2'\preccurlyeq\cdots$ and $T_0\preccurlyeq T_1\preccurlyeq T_2\preccurlyeq\cdots$  be exhaustions of  locally finite $\Lambda$-metric trees trees $T'$ and $T$, respectively.   Let $\{\varphi_n:T_n'\to T_n\}_{n\ge 0}$ be  a family of finite harmonic tree maps  that is compatible under truncation. 
 A \emph{simultaneous lift} of this family consists of smooth proper $K$-curves $X'$ and $X$, a finite morphism
$f:X'\to X$, nested triangulations $V_n'\subseteq V_{n+1}', D_n'\subseteq D_{n+1}'$ on $X'$, and
$V_n\subseteq V_{n+1}, D_n\subseteq D_{n+1}$ on $X$, together with isometries
$\iota_n':\Sigma(X',V_n'\cup D_n')\to T_n'$ and $\iota_n:\Sigma(X,V_n\cup D_n)\to T_n$, 
compatible under truncation, such that, for every $n\geq0$,
$$\iota_n\circ f^{\mathrm{an}}\big|_{\Sigma(X',V_n'\cup D_n')}=\varphi_n\circ\iota_n'. $$
\end{definition}

\subsection{Local Hurwitz realizability}\label{sec:Hurwitz}
We now formulate the local algebraic condition needed to enrich a harmonic tree map to a harmonic morphism of metrized complexes. 
Let  $(f,\deg):T_1\to T_2$ be a tree map.  A \emph{genus-zero marking} assigns to
each vertex $x$ a smooth projective curve $C_x\cong\mathbb P^1_{\widetilde{\mathbb{C}}_v}$ and an
injective map $\iota_x:\operatorname{Tan}_xT_i\hookrightarrow C_x(\widetilde{\mathbb{C}}_v)$,
where $i=1$ or $2$  according to the tree containing $x$.

\begin{definition}\label{def:local Hurwitz condition}
The map $(f,\deg)$ satisfies the \emph{local Hurwitz condition} at $x\in V(T_1)$ if there is a finite separable morphism
$$\overline f_x:C_x\to C_{f(x)}$$
of degree $\deg_x$ such that, for every
$\vec v\in\operatorname{Tan}_xT_1$,
$$\overline f_x\bigl(\iota_x(\vec v)\bigr)=\iota_{f(x)}\bigl(T_xf(\vec v)\bigr),\ \ \text{and}\ \ \deg_{\iota_x(\vec v)}(\overline f_x)=\deg_{\vec v}.$$
 If in addition either $p=0$ or $p\nmid\deg_xf$ and $p\nmid\deg_{\vec v}f$ for every $x\in V(T')$ and $\vec v\in\operatorname{Tan}_x(T_1)$, we say $(f,\deg)$ satisfies the \emph{tame local Hurwitz condition} at $x$. 
\end{definition}

The following gives criterion to verify the local tame Hurwitz condition. 

\begin{proposition} \cite[Example 3.6 and Remark 3.9]{Amini15II}\label{prop:Hurwitz}
Let $(f,\deg): T_1\to T_2$ be a tree map that is harmonic at $x\in V(T_1)$. Assume that  \begin{enumerate}
\item the Riemann-Hurwitz remainder $R_{\deg}(x)=0$; 
\item $\deg_{\vec v_x(\infty)}=\deg_x$ for a direction $\vec v_x(\infty)\in\operatorname{Tan}_x(T_1)$; and
\item $p=0$ or $p>\deg_x$.
\end{enumerate}
Then for any genus-zero marking $\operatorname{Tan}_{f(x)}T_2\hookrightarrow C_{f(x)}(\widetilde{\mathbb{C}}_v)$, there exist a marking $\operatorname{Tan}_xT_1\hookrightarrow C_x(\widetilde{\mathbb{C}}_v)$ such that $(f,\deg)$ satisfies the tame local Hurwitz condition at $x$. 
\end{proposition}
Recall from \S\ref{sec:polynomial-like} for the full extension of a polynomial-like tree map.
\begin{corollary}\label{cor:poly-whole}
Let $(F,\deg):T\to T$ be a polynomial-like tree map, and let $(\widetilde F, \widetilde\deg): \widetilde T\to \widetilde T$ be a \emph{full extension} of $(F,\deg)$. Assume that $p=0$ or $p>\deg F$. Then there exist genus-zero markings $\operatorname{Tan}_xT_1\hookrightarrow C_x(\widetilde{\mathbb{C}}_v)$ for all  $x\in V(\widetilde T)$ such that $(\widetilde F, \widetilde\deg)$ satisfies the tame local Hurwitz condition at all vertices in $V(\widetilde T)$.
\end{corollary}
\begin{proof}
Fix  a genus-zero marking $\iota_x: \operatorname{Tan}_xT\hookrightarrow C_x(k)$ for any vertex  $x\in ]r_T, \widetilde F(r_T)]$ such that the direction in  toward $\infty$ and the direction containing $r_T$ in $\operatorname{Tan}_xT$ maps to $\infty$ and $0$ in $C_x$, respectively.  For a vertex $y\in ]\widetilde F^{\circ 2}(r_T),\widetilde F^{\circ 3}(r_T)]$, then there is vertex $x\in ]r_T, \widetilde F(r_T)]$ such that $\widetilde F(x)=y$. , we can choose a genus-zero marking $\iota_y: \operatorname{Tan}_yT\hookrightarrow C_y(k)$  such that the map $\overline f_x:C_x\to C_{f(x)}$ is $z\to z^{\deg F}$ and $\overline f_x(\iota_x(\vec v))=\iota_y(T_xf(\vec v))$. Inductively, we can find a desired genus-zero marking for any vertex in $]\widetilde F(r_T),\infty[$. 

For any vertex in  $V(\widetilde T\setminus ]r_T,\infty[)$, it eventually maps to a vertex in $]r_T, \widetilde F(r_T)]$. Then repeatedly applying Proposition \ref{prop:Hurwitz}, we can obtain desire  genus-zero markings at each vertex in $V(\widetilde T\setminus[r_T,\infty[)$. 
\end{proof}

\subsection{Simultaneous lifting}\label{sec:ps}
Let $T'$ and $T$ be locally finite, possibly infinite, $\Lambda$-metric trees. Choose exhaustions
$$T_0'\preccurlyeq T_1'\preccurlyeq T_2'\preccurlyeq\cdots \qquad\text{and}\qquad T_0\preccurlyeq T_1\preccurlyeq T_2\preccurlyeq\cdots$$
of $T'$ and $T$, respectively, in the sense of Definition \ref{def:exhaustion}.

 Let $\{\varphi_n:T_n'\to T_n\}_{n\ge 0}$ be  a family of finite harmonic tree maps that is compatible under truncation. Suppose that the Riemann-Hurwitz remainder  $R_{\deg_n}(x)=0$ at any $x\in V(T'_n)$. A \emph{compatible genus-zero enrichment} of this family is a sequence of harmonic morphisms of metrized complexes
$$\boldsymbol\varphi_n:\mathcal C_n'\to\mathcal C_n$$
 satisfying the following conditions:
\begin{enumerate}[label=\textup{(\roman*)}]
\item the underlying harmonic tree map is $\varphi_n$;
\item every vertex curve of $\mathcal C_n'$ and $\mathcal C_n$ is isomorphic to $\PP^1_k$;
\item  under the canonical bijections $\operatorname{Tan}_x(T_n')\to\operatorname{Tan}_x(T_{n+1}')$ and $\operatorname{Tan}_y(T_n)\to\operatorname{Tan}_y(T_{n+1})$
for every $x\in V(T_n')$ and $y\in V(T_n)$, the local morphism $\overline{\varphi}_{n,x}$ of $\boldsymbol\varphi_n$ and $\overline{\varphi}_{n+1,x}$ of $\boldsymbol\varphi_{n+1}$ agree for every $x\in V(T_n')$.
\end{enumerate}

Suppose that $\{\boldsymbol\varphi_n:\mathcal C_n'\to\mathcal C_n\}_{n\ge 0}$ is such a compatible genus-zero enrichment, and that  the complexes $\mathcal C_n$ are realized by nested triangulations $(X,V_n\cup D_n)$ of a fixed curve $X\cong\PP^1_{\mathbb C_v}$. A \emph{compatible prescribed-source datum} for $\{\boldsymbol\varphi_n\}_{n\ge 0}$ consists, for every $n\ge 0$, of a triangulation $(X,U_n\cup B_n)$ and an isomorphism of metrized complexes
$$ j_n:\mathcal C_n'\to \mathcal C(X,U_n\cup B_n)$$ 
such that 
\begin{enumerate}
 \item $U_n\subseteq U_{n+1}$ and $B_n\subseteq B_{n+1}$;
  \item after restricting both sides to the data retained at level $n$, the
        isomorphism $j_{n+1}$ agrees with $j_n$.
\end{enumerate}

\begin{theorem}\label{thm:prescribed}
Let $T_0'\preccurlyeq T_1'\preccurlyeq T_2'\preccurlyeq\cdots$ and $T_0\preccurlyeq T_1\preccurlyeq T_2\preccurlyeq\cdots$  be exhaustions of  locally finite $\Lambda$-metric trees trees $T'$ and $T$, respectively.   Let $\{\varphi_n:T_n'\to T_n\}_{n\ge 0}$ be  a family of tame  finite harmonic tree maps of degree $d\ge 2$, compatible under truncation, such that the  Riemann-Hurwitz remainder  vanishes at any vertex of $T'_n$.  Let  $\{\boldsymbol\varphi_n:\mathcal C_n'\to\mathcal C_n\}_{n\ge 0}$ be a compatible genus-zero enrichment of this family. Assume the following conditions hold: 
\begin{enumerate}[label=\textup{(\roman*)}]
\item The complexes $\mathcal C_n$ are realized by nested triangulations $(X,V_n\cup D_n)$ of a fixed curve $X\cong\PP^1_{\mathbb C_v}$.
\item There is a compatible prescribed-source datum $j_n:\mathcal C_n'\to\mathcal C(X, U_n\cup B_n)$.
\item For every $n\ge 0$,  there exists a lift
$$f_n:(X_n',V_n'\cup D_n')\to (X,V_n\cup D_n)$$
of $\boldsymbol\varphi_n$, together with an isomorphism of triangulated punctured
curves
$$\iota_n: (X_n',V_n'\cup D_n')\to(X,U_n\cup B_n)$$
lifting $j_n$.

\item There exist three distinct $\mathbb C_v$-rational punctures $a, b, c$ belonging to $B_0\subseteq B_n$, and  for every $n\ge 0$, three punctures  $a'_n, b'_n,c'_n\in D'_n$  such that 
$$\iota_n(a'_n)=a, \ \ \ \iota_n(b'_n)=b, \ \ \ \iota_n(c'_n)=c.$$
\end{enumerate}
Then there exist a curve $X'\cong\PP^1_{\mathbb C_v}$, a finite morphism  $f:X'\to X$ of degree $d$,
and an isomorphism $\iota:X'\to X$ such that $f$ is a simultaneous lift of $\{\varphi_n\}_{n\ge 0}$ and $\iota$ is  a simultaneous lift of the underlying tree maps of $j_n$. Consequently, the degree $d$ self-map
$$f\circ\iota^{-1}:X\to X$$
is a simultaneous lift of $\{\varphi_n\circ j_n^{-1}: \Sigma(X, U_n\cup B_n)\to T_n\}_{n\ge 0}$.
\end{theorem}

\begin{proof}
For each \(n\geq0\), consider pairs $(f_n,\iota_n)$,  where $f_n: (X_n',V_n'\cup D_n')\to(X,V_n\cup D_n)$ is a lift of $\boldsymbol\varphi_n$, and $\iota_n: (X_n',V_n'\cup D_n')\to(X,U_n\cup B_n)$ is an isomorphism of triangulated punctured curves that realizes $j_n$ and sends $a'_n, b'_n,c'_n\in D'_n$  to  $a, b, c\in B_n$, respectively. 
We define an isomorphism equivalent relation on such pairs:  $(f_n,\iota_n)$ and $(\widetilde f_n,\widetilde\iota_n)$ are isomorphism if there exists an  $X$-isomorphism
$\theta$ between $f_n$ and $\widetilde f_n$ such that $\widetilde\iota_n\circ\theta=\iota_n$. 
Let \(\mathscr L_n\) be the set of isomorphism classes of such pairs.  By the assumption, $\mathscr L_n$ is nonempty.

We claim that $\mathscr L_n$ is finite. Let $\mathscr A_n$ be the set of the $X$-isomorphism classes of lifts of $\varphi_n$.  
Forgetting the  isomorphism $\iota_n$ defines a map
$$\pi_n:\mathscr L_n\to\mathscr A_n,\qquad [(f_n,\iota_n)]\mapsto[f_n].$$
Since $\mathscr A_n$ is non-empty and finite by  Proposition \ref{prop:finite}, it suffices to show that $\pi_n$ is finite to one. Consider the $X$-isomorphisms $\alpha: X'_{n,1}\to X'_{n,2}$ of lifts of $\boldsymbol\varphi_n$ such that $\alpha(\iota_{n,1}^{-1}(w))=\iota_{n,2}^{-1}(w)$ for any $w\in\{a,b,c\}$, and denote by $\mathscr A_n^{\mathrm{rig}}$ the  set of corresponding  equivalence classes. We obtain a natural forgetful map 
$$q_n: \mathscr A_n^{\mathrm{rig}}\to \mathscr A_n.$$
Observe that for any $[f_n]\in \mathscr A_n$, 
$$|q_n^{-1}([f_n])|\le |f_n^{-1}(a)|\cdot|f_n^{-1}(b)|\cdot|f_n^{-1}(c)|\le d^3.$$
It follows that $\mathscr A_n^{\mathrm{rig}}$ is finite.  

Note that  $\iota_{n,2}\circ\alpha\circ\iota_{n,1}^{-1}\in\operatorname{Aut}(X)$ fixes $a,b,c$ pointwise.  
We have $$\iota_{n,2}\circ\alpha\circ\iota_{n,1}^{-1}=\operatorname{id}_X,$$
since $X\cong\PP^1_{\mathbb C_v}$. Thus $\iota_{n,2}\circ\alpha=\iota_{n,1}$. Thus the natural forgetful map 
$$q'_n: \mathscr L_n\to \mathscr A_n^{\mathrm{rig}}$$
 is injective and hence 
 $$|\mathscr L_n|\le|\mathscr A_n^{\mathrm{rig}}|.$$
 Noting that $\pi_n=q_n\circ q'_n$, we conclude that $\mathscr L_n$ is finite.

Compatibility of the prescribed-source conditions under restriction yields the maps
$$\rho_{n+1,n}:\mathscr L_{n+1}\longrightarrow\mathscr L_n,$$
obtained by forgetting the triangulations and markings introduced after level $n$. Consider the graph whose vertices at level $n$ are the elements of $\mathscr L_n$, with each $\ell_{n+1}\in\mathscr L_{n+1}$ joined to $\rho_{n+1,n}(\ell_{n+1})$. Then adjoining a root connected to every element of $\mathscr L_0$, we get  an infinite, locally finite rooted tree, since every level is finite and nonempty. Then K\"onig's lemma therefore gives an infinite path
$$\ell_0\leftarrow\ell_1\leftarrow\ell_2\leftarrow\cdots$$
in this infinite tree satisfying $\rho_{n+1,n}(\ell_{n+1})=\ell_n$. Choose a representative$(f_n,\iota_n)$ of each $\ell_n$. The relation
$\rho_{n+1,n}(\ell_{n+1})=\ell_n$ provides an isomorphism
$$\theta_{n+1,n}:X_{n+1}'\to X_n'$$
which preserves all source triangulations and marking data retained from level $n\ge 0$ and satisfies
$$f_n\circ\theta_{n+1,n}=f_{n+1}, \qquad\iota_n\circ\theta_{n+1,n}=\iota_{n+1}.$$

Set
$$X':=X_0', \qquad f:=f_0, \qquad \iota:=\iota_0.$$
Since $T'_0$ is a tree and every vertex curve of $\mathcal C'_0$ has genus zero, by the genus formula for a skeleton \cite[Remark 4.18]{Baker14},
$$g(X')=g(\mathcal C'_0)=0.$$
It follows that $X'\cong\PP^1_{\mathbb C_v}$. 
For $n\geq1$, define
$$\Theta_n:=\theta_{1,0}\circ\theta_{2,1}\circ\cdots\circ\theta_{n,n-1}:X_n'\to X'.$$
Then
$$f\circ\Theta_n=f_n, \qquad \iota\circ\Theta_n=\iota_n.$$
Transporting the triangulation and markings of $X_n'$ to $X'$ via $\Theta_n$ gives a triangulation $(X',V_n'\cup D_n')$.
Since the isomorphisms $\Theta_n$ preserve all previously retained data, these triangulations are nested. Moreover, for every $n\geq0$, the morphism
$f:(X',V_n'\cup D_n')\to(X,V_n\cup D_n)$ is a lift of $\boldsymbol\varphi_n$ and the  isomorphism $\iota:(X',V'_n\cup D'_n)\to(X,U_n\cup B_n)$ is a lift of $j_n$.
Consequently, for  each $n\geq 0$, the map 
$$f\circ\iota^{-1}:(X, U_n\cup B_n)\to (X, V_n\cup D_n)$$
 is a lift of $\boldsymbol\varphi_n\circ j_n^{-1}:\mathcal C(X',V'_n\cup D'_n)\to\mathcal C_n$. Hence $f\circ\iota^{-1}:X\to X$ is a simultaneous lift of $\{\varphi_n\circ j_n^{-1}\}_{n\ge0}$. 
\end{proof}

\section{Proof of the realization theorem}\label{sec:proof-realization}

We now combine the combinatorial realization of \S\ref{sec:tree-poly} with the lifting results of \S\ref{sec:lifting}. We first prove a relative realization lemma that places nested genus-zero metrized complexes on a single curve. We then apply Theorem \ref{thm:prescribed} to obtain a required polynomial.

\subsection{Relative realization of genus-zero metric complexes}
Let 
$$\mathcal C:=\bigl(T,\{C_x\}_{x\in V(T)},\{\operatorname{red}_x\}_{x\in V(T)}\bigr)\ \ \text{and}\ \ \mathcal C':=\bigl(T',\{C'_x\}_{x\in V(T')},\{\operatorname{red}'_x\}_{x\in V(T')}\bigr)$$
be two $\Lambda$-metrized complexes of genus-zero over finite trees.  We say $\mathcal C$ is a \emph{subcomplex} of $\mathcal C'$ if $T$ is identified isometrically with a connected subtree of $T'$, possibly after a finite subdivision of the edges and legs of $T$, and if $C_x=C'_x$ and $\operatorname{red}_x=\operatorname{red}'_x|_{\operatorname{Tan}_x(T)}$ for every $x\in V(T)\subseteq V(T')$. 
\begin{lemma}\label{lem:relative}
\label{lem:relative-realization}
Let $\mathcal C$ be a subcomplex of $\mathcal C'$, and let a triangulated punctured $\mathbb{C}_v$-curve $(X,V\cup D)$ such that  $\mathcal{C}(X, V\cup D)$ is isomorphic to $\mathcal C$. Then  there exist $V'\supseteq V$ and $D'\supseteq D$ such that  $\mathcal{C}(X, V'\cup D')$ is isomorphic to $\mathcal C'$. Moreover, the latter isomorphism may be chosen to restrict to the given isomorphism $\mathcal C(X,V\cup D)\cong\mathcal C$.
\end{lemma}
\begin{proof}
Write $\mathcal C:=\bigl(T,\{C_x\}_{x\in V(T)},\{\operatorname{red}_x\}_{x\in V(T)}\bigr)$ and $\mathcal C':=\bigl(T',\{C'_x\}_{x\in V(T')},\{\operatorname{red}'_x\}_{x\in V(T')}\bigr)$
We first realize any vertices of $T'$ that subdivide  edges or legs of $T$. 
Let $A$ be the set of  vertices of $T'$ lying in the interiors of edges or legs of  $T$. Since all edge lengths and
subdivision distances belong to $\Lambda$, every point of $A$ corresponds to a type II point of $X^{an}$. 
For $x\in A$, let $C_x$ denote the reduction curve at the corresponding type II point. Since $X$ has genus zero,
$C_x\cong\mathbb P^1_{\widetilde{\mathbb{C}}_v}$, and also $C'_x\cong\mathbb P^1_{\widetilde{\mathbb{C}}_v}$. Noting that $\mathrm{Tan}_xT$ contains exact $2$ directions, we can choose an isomorphism $C'_x\to C_x$
sending the two marked points associated to these directions to the corresponding tangent directions. It follows that $\operatorname{red}'_x\big|_{\mathrm{Tan}_x(T)}=\operatorname{red}_x$

After making these subdivisions, we may assume that $T\subseteq T'$ is an inclusion of trees for which the closure of each component of $T'\setminus T$ meets $T$ in a single vertex.
Let $H$ be one such component, attached at a vertex $x\in T$, and regard $x$ as the root of $H$. For $\vec{v}\in\mathrm{Tan}_xT'\setminus\mathrm{Tan}_xT$,  the marked point of $C'_x$ corresponding to $\vec v$ is distinct from the marked points for $\mathrm{Tan}_xT$.  Moreover, this marked point
corresponds to a tangent direction at the type II point $\xi_x$ corresponding to $x$, and hence
to an open Berkovich ball $B(\vec v)\subseteq X^{\mathrm{an}}\setminus\Sigma(X,V\cup D)$.

We construct the realization of $H$ recursively inside $B(\vec v)$. Let $]x,y[$ be an edge in $H$, and let $\ell\in\Lambda$ be the length of $]x,y[$.
Choose a type II point $\xi_y$ in $B(\vec v)$ such that $\rho(\xi_x,\xi_y)=\ell$.  Since the residue curve at $y$ is naturally isomorphic to
$\mathbb P^1_k$,  choose an isomorphism form $C'_y$ to this residue curve sending the marked point for $]x,y[$ to the
tangent direction at $\xi_y$ pointing toward $\xi_x$. The remaining marked points of $C'_y$ then determine distinct tangent directions at $\xi_y$,
all different from the direction toward $\xi_x$. These directions correspond to pairwise disjoint open Berkovich balls contained in
$B(\vec v)$.

For each bounded edge incident $y$ in $T'\setminus]x,y[$, choose in the corresponding open ball
a type II point at the prescribed distance from $\xi_y$. For each leg leaving $y$, choose a type I point in the corresponding open ball. We then repeat
the same construction at every newly realized vertex. Since $H$ is finite, the procedure terminates after finitely many steps and realizes $H$, together with all its residue curves and markings, inside $B(\vec v)$.

Apply this construction for every component of $T'\setminus T$. 
Let $V_0$
be the set of all the new type II vertices, and let $D_0$ be the set of new type I endpoints representing the new legs. Set
$V':=V\cup V_0$ and $D':=D\cup D_0.$
Then  the metrized complex  $\mathcal{C}(X,V'\cup D')$  is isomorphic to $\mathcal C'$, and this isomorphism restricts to the isomorphism  $\mathcal{C}(X,V\cup D)\to\mathcal{C}$. 
\end{proof}

\subsection{Proof of Theorem \ref{thm:intro-realization}}
We now prove  Theorem \ref{thm:intro-realization}. 
\begin{proof}[Proof of Theorem \ref{thm:intro-realization}]
Let $\mathcal{D}$ be an admissible initial datum. Then by Theorem \ref{thm:poly-like thm}
 there exists a polynomial-like tree map $F:T\to T$ realizing $\mathcal{D}$. Let  
$(\widetilde F, \widetilde\deg): \widetilde T\to \widetilde T$
be a full extension of $(F,\deg)$, which has a  a single genus zero enrichment 
$\widetilde{\mathbf{F}}:\widetilde{\mathcal{C}}\to \widetilde{\mathcal{C}}.$

Consider the corresponding family  $\{(\widetilde F,\widetilde\deg)|_{\widetilde T^{'(n)}}: \widetilde T^{'(n)}\to \widetilde T^{(n-1)}\}_{n\geq1}$ that is compatible under truncation given in \S\ref{sec:polynomial-like}.  For each $n\ge 0$, define 
 $$\mathcal{C}'_n:=\widetilde{\mathcal{C}}|_{\widetilde T^{'(n)}},\ \ \text{and}\ \ \mathcal{C}_n:=\widetilde{\mathcal{C}}|_{\widetilde T^{(n)}}.$$
 Then the restriction
 $\widetilde{\mathbf{F}}|_{\mathcal{C}'_n}: \mathcal{C}'_n\to\mathcal{C}_{n-1}$ is a  compatible genus-zero enrichment.

Let $(X,V'_0\cup D'_0)$  be  a triangulated punctured $\mathbb{C}_v$-curve such that  $\mathcal{C}(X, V'_0\cup D'_0)$ is isomorphic to $\mathcal C'_0$ by Proposition \ref{prop:exist-curve}. Considering the genus, we have $X\cong\mathbb{P}^1_{\mathbb{C}_v}$. Moreover, since $T^{'(0)}$ has at least $3$ distinct legs, we can mark $3$ distinct points in $D'_0$.

Since  $\widetilde T^{'(n)}\subseteq \widetilde T^{'(n+1)}$,  $\widetilde T^{(n)}\subseteq \widetilde T^{(n+1)}$ and $\widetilde T^{'(n)}\subseteq\widetilde T^{(n)}$, we have that $\mathcal{C}'_0$ is a subcomplex of $\mathcal{C}_0$,  $\mathcal{C}'_n$ is a subcomplex of $\mathcal{C}'_{n+1}$,and $\mathcal{C}_n$ is a subcomplex of $\mathcal{C}_{n+1}$. 
 By Lemma \ref{lem:relative},  there are  triangulated punctured $\mathbb{C}_v$-curves $(X, V_n'\cup D_n')$ and $(X, V_n\cup D_n)$ such that 
 \begin{itemize}
 \item $V'_n\subseteq V'_{n+1}$, $D'_n\subseteq D'_{n+1}$, and  $V_n\subseteq V_{n+1}$, $D_n\subseteq D_{n+1}$;
 \item $V'_n\subseteq V_n$ and  $D'_n\subseteq D_n$; and 
  \item $\mathcal{C}(X, V'_n\cup D'_n)$ is isomorphic to $\mathcal C'_n$ and $\mathcal{C}(X, V_n\cup D_n)$ is isomorphic to $\mathcal C_n$.
\end{itemize}
 Thus the isomorphism $j_n: \mathcal C'_n\to\mathcal{C}(X, V'_n\cup D'_n)$  is a compatible prescribed-source datum
 
 By Proposition \ref{prop:finite}, consider a lift of  $\widetilde{\mathbf{F}}|_{\mathcal{C}'_n}$
 $$f_n: (X'_n,  U'_n\cup B'_n)\to (X, V_{n-1}\cup D_{n-1}).$$ We claim  that $j_n$  has an isomorphism lift $\iota_n: (X_n',U'_n\cup B'_n)\to(X, V'_n\cup D'_n)$. To establish this claim, we apply the local lifting theorem, see \cite[\S6.17]{Amini15}. Pick $x\in V(\widetilde T^{'(n)})$ and $y\in V(\widetilde T^{(n-1)})$ with $\widetilde F(x)=y$. Consider the punctured star-shaped curve $(X(y), y, D_{n-1}(y))$, where  $X(y)$ is the subset of $X^{\mathrm{an}}$ whose natural projection to $\widetilde T^{(n-1)}=\Sigma(X, V_{n-1}\cup D_{n-1})$ is the componenet of $\{y\}\cup(\Sigma(X, V_{n-1}\cup D_{n-1})\setminus V_{n-1})$ containing $y$, and  $D_{n-1}(y)$ is the punctures $D_{n-1}\cap X(y)$. Similarly, consider also the punctured star-shaped curves $(X'_n(x), x, B'_n(x))$ and $(X(x), x,D'_n(x))$. Observe that the map $\overline{\widetilde{\mathbf{F}}|_{\mathcal{C}'_n}}:C_x\to C_y$ can lift to  a $\mathbb{C}_v$-morphism 
$$g_{n,x}: (X(x), x,D'_n(x))\to (X(y), y, D_{n-1}(y)).$$ 
Then by \cite[Theorem 6.18]{Amini15}  the restriction of $f_n$ on $(X'_n(x), x,B'_n(x))$ 
$$f_{n,x}:(X'_n(x), x,B'_n(x))\to (X(y), y, D_{n-1}(y))$$  is $X(y)$-isomorphism to $g_{n,x}$, that is, there exists an isomorphism
$$\alpha_x:(X'_n(x), x,B'_n(x))\to (X(x), x,D'_n(x))$$
 such that $f_{n,x}=g_{n,x}\circ\alpha_x$.
For an edge $e:=]x_1,x_2[\in E(\widetilde T^{'(n)})$,  define $\beta_e:=\alpha^{-1}_{x_2}\circ\alpha_{x_1}$ 
 on the annulus $A_e:=X(x_1)\cap X(x_2)$. Then  on $A_e$,
 $$\alpha_{x_2}\circ\beta_e=\alpha_{x_2}.$$ On each $X'_n(x)$, considering the local isomorphism $\alpha_x$ and then gluing by $\beta_e$, we get an analytic isomorphism of punctured curves $\iota_n^{\mathrm{an}}: X_n'^{\mathrm{an}}\setminus B'_n\to X^{\mathrm{an}}\setminus D'_n.$
Since the local isomorphisms identify the directions containing punctures and marked points, the map $\iota_n^{\mathrm{an}}$ extends uniquely across the punctures
to an analytic isomorphism 
$$\iota_n^{\mathrm{an}}: X_n'^{\mathrm{an}}\to X^{\mathrm{an}}$$
satisfying $\iota_n^{\mathrm{an}}(B_n')=D'_n$ and $\iota_n^{\mathrm{an}}(U'_n)=V'_n$. Since $X_n'$ and $X$ are proper algebraic curves, the non-archimedean GAGA \cite[\S 3.4]{Berkovich90} implies that $\iota_n^{\mathrm{an}}$ is the analytification of a unique algebraic isomorphism
$$\iota_n:X_n'\to X.$$
It follows that the isomorphism $\iota_n$ is a lift of $j_n$.

 Then by Theorem \ref{thm:prescribed}, we obtain a degree $d$ self-map $G:X\to X$ 
which is a simultaneous lift of $\{\widetilde F|_{\widetilde T^{'(n)}}\circ j_n^{-1}: \Sigma(X, V'_n\cup D'_n)\to \widetilde T^{(n-1)}\}_{n\ge 0}$. Observe that the point in $X(\mathbb{C}_v)$ corresponding the end $\infty$ of $\widetilde T$ is fixed and has degree $d$. Choosing a coordinate on $X\cong\mathbb P^1_{\mathbb{C}_v}$, sending this point to $\infty\in \mathbb P^1_{\mathbb{C}_v}$, we conclude that $G$ is a polynomial. Thus $\mathcal{D}$ is realized by the polynomial $G\in\mathbb{C}_v[z]$. 

Conversely, let $f\in\mathbb{C}_v[z]$ be a tame polynomial of degree $d$ realizing an initial datum $\mathcal D:=((d_i)_{i=1}^n, (E_j)_{j=1}^m, (a_i)_{j=1}^m)$ of degree $d$. Then by  Proposition \ref{prop:nonclassical-julia} (1), at least one critical point of $f$ is contained  in the basin of $\infty$. By Lemma \ref{prop:trucco-local-degree}, counting the critical points, we conclude that  $\sum_{i=1}^n(d_i-1)\le d-2$. Then considering the fixed points contained in  Berkovich closed disks whose boundaries are type II fixed points, we have that $\sum_{j: a_j=1}\prod_{b\in E_j} b\le d$. Thus  $\mathcal D$ is admissible. 
 \end{proof}

\section{Applications}\label{sec:applications-proofs}

We conclude by proving the two applications stated in the introduction.

\subsection{Repelling Artin--Mazur zeta functions}

\begin{proof}[Proof of Proposition \ref{prop1}]
For statement (1),  $\phi\in\mathbb{C}_v[z]$ is simple if and only if classical Julia set is empty, so it is if and only if $\phi$ has no type I repelling cycles, which is equivalent to $\zeta_\phi(\mathbb C_v,t)=1$. 

For statement (2), $\phi\in\overline{S_d}(\mathbb C_v)$ if and only if the Berkovich Julia set $\mathcal{J}(\phi)$ is contained on type I points (see \cite[Theorem A]{Kiwi22}) It is if and only if  $\left|\operatorname{Fix}_{\mathrm{rep}}\bigl(\mathbb{C}_v,\phi^{\circ n}\bigr)\right|=d^n$, which is equivalent to that $\zeta_\phi(\mathbb C_v,t)=1/(1-dt)$.
\end{proof}

For $\phi\in\mathbb{C}_v[z]$, using the type II cycles in $\mathcal J(\phi)$ and their degrees, we can count immediately  the classical fixed point of $\phi^{\circ n}$. 
Recall that, for any $n\ge 1$, 
$$\operatorname{Fix}_{\mathrm{rep}}\bigl(\mathbb{C}_v,\phi^{\circ n}\bigr):=\left\{z\in\mathbb C_v:\phi^{\circ n}(z)=z,\ |\bigl(\phi^{\circ n}\bigr)'(z)|_v>1\right\}.$$

\begin{proposition}\label{prop:type-I-fixed-count}
Let $\phi\in\mathbb{C}_v[z]$ be a nonsimple tame polynomial of degree $d$, and let
$\mathcal O_1,\ldots,\mathcal O_m$ be all the type II cycles of $\phi$ with periods $n_1, \ldots, n_m$, respectively. Then, for every $n\geq1$,
$$\left|\operatorname{Fix}_{\mathrm{rep}}\bigl(\mathbb{C}_v,\phi^{\circ n}\bigr)\right|=d^n-\sum_{\substack{1\leq j\leq m\\n_j\mid n}}n_j(\deg_{\mathcal O_j}\phi)^{n/n_j}.$$
\end{proposition}
\begin{proof}
Since $\mathbb{C}_v$ has characteristic $0$, the polynomial $\phi^{\circ n}(z)-z$ has degree $d^n$. By Proposition \ref{prop:nonclassical-julia} (3),  for any solution $x_0\in\mathbb{C}_v$ of $\phi^{\circ n}(z)-z$, we have either $x_0\in \operatorname{Fix}_{\mathrm{rep}}\bigl(\phi^{\circ n}\bigr)$ or there is a type II repelling periodic point $\xi\in]x_0,\infty[$. 
 A type II cycle $\mathcal O_j$ contributes only when $n_j\mid n$. In that case, each of the $n_j$ points of $\mathcal O_j$ is fixed by $\phi^{\circ n}$, and its local degree is $\deg_x\bigl(\phi^{\circ n}\bigr)=(\deg_{\mathcal O_j}\phi)^{n/n_j}$. Thus the conclusion holds. 
 \end{proof}

\begin{proof}[Proof of Theorem \ref{thm:zeta}]
Note that if a polynomial $\phi\in\mathbb{C}_v[z]$ realizes an initial datum of degree $d$, then $\phi$ is non-simple polynomial in $\phi\in\operatorname{Poly}_d(\mathbb C_v)\setminus\overline{S_d}(\mathbb C_v)$. Then by Theorem \ref{thm:intro-realization}, we only need to show that if $\phi\in\mathbb{C}_v[z]$ realizes an initial datum $\left((d_i)_{i=1}^n, (E_j)_{j=1}^m, (a_j)_{j=1}^m\right)$ of degree $d$, then 
$$\zeta_\phi(\mathbb{C}_v,t)=\frac{\prod_{j=1}^m\left(1-\delta_jt^{a_j}\right)}{1-dt}.$$
By Proposition \ref{prop:type-I-fixed-count}, we have that 
$$\left|\operatorname{Fix}_{\mathrm{rep}}\bigl(\mathbb{C}_v,\phi^{\circ n}\bigr)\right|=d^n-\sum_{\substack{1\leq j\leq m\\a_j\mid n}}a_j(\deg_{\mathcal O_j}\phi)^{n/a_j},$$
where $\mathcal{O}_j$ is a type II cycle of period $a_j$. Noting that $\deg_{\mathcal O_j}\phi=\delta_j$, we compute 
\begin{align*}
\ln(\zeta_\phi(\mathbb{C}_v,t))&=\sum_{n=1}^{\infty}\left(d^n-\sum_{\substack{1\leq j\leq m\\a_j\mid n}}a_j\delta_j^{n/a_j}\right)\frac{t^n}{n}=\ln\frac{1}{1-dt}-\sum_{1\le j\le m}\sum_{i\ge 1}\frac{(\delta_jt^{a_j})^i}{i}\\
&=\ln\frac{1}{1-dt}-\sum_{1\le j\le m}\ln\frac{1}{1-\delta_jt^{a_j}}=\ln \frac{\prod_{j=1}^m\left(1-\delta_jt^{a_j}\right)}{1-dt}.
\end{align*}
Thus the conclusion holds. 
\end{proof}

\subsection{Period--degree data for rescaling limits}

\begin{proof}[Proof of Theorem~\ref{thm:rescaling}]
By Theorem~\ref{thm:intro-realization}, it suffices to show that if an
admissible initial datum $\mathcal D$ of degree $d$ is realized by a
polynomial $\phi\in\mathbb L[z]$, 
then it is realized by a polynomial induced by a holomorphic family of polynomials over $\mathbb{C}$.

By Remark~\ref{rem:no-critical}, we may choose $\phi$ so that its Julia set
contains no classical critical points. Let $r$ be the root of the Trucco
tree $\mathcal T_\phi$. We may therefore choose $\ell_0>0$ sufficiently large that $\deg_x\phi=1$
 for every $x\in\mathcal T_\phi\setminus ]r,\infty[$ with $\rho(x,r)\geq\ell_0$. Then all the type II periodic cycles of $\phi$ are contained in the disk of radius $\ell_0$ centered at $r$. 

Let $U(r,\ell_0)$ be the set consisting of points $x\in\mathbb{A}^{1,an}_{\mathbb{L}}$ with $\rho(x,r)<\ell_0$. 
We can  truncate the coefficients  of $\phi$  and obtain a polynomial $\psi\in\mathbb{C}[t^{1/m}, t^{-1/m}][z]$, for a sufficiently large $m$, such that $\psi(x)=\phi(x)$ for any $x\in U(r,\ell_0)$.  In particular, $\psi$ realizes the same initial datum $\mathcal D$. Then substituting $s=t^{1/m}$, we obtain a polynomial $f\in\mathbb{C}[s,s^{-1}][z]$. In particular, $\psi$ can be induced by a holomorphic family of polynomials over $\mathbb{C}$. As the substitution $s=t^{1/m}$ induces a conjugation between $f$ and $\psi$ on the corresponding Berkovich projective lines, we conclude that  $f$ realizes the same initial datum $\mathcal D$.
\end{proof}

\appendix
\section{A non-rational  Artin-Mazur zeta function}\label{sec:transcendental}

Let $\mathbb{C}_3$ be the completion of an algebraic closure of $\mathbb Q_3$, associated with the natural absolute value $| \cdot |_3$. In this appendix, we present an example of polynomial $\phi\in\mathbb{C}_3[z]$ possessing non-rational  Artin-Mazur zeta function $\zeta_\phi(\mathbb{C}_3,t)$.

Consider the polynomial $\phi:\mathbb{C}_3\to \mathbb{C}_3$ defined by 
$$\phi(z)=\frac{z^4}{3}+\frac{2z^3}{3}.$$
The dynamics of this polynomial is described in
\cite[Example 10.20 and Exercise 10.16]{Benedetto19}. In particular, $\phi$ has infinitely many attracting cycles in $\mathbb{C}_3$. 

The goal of this appendix is to show the following result. 
\begin{theorem}\label{thm:non-rational}
The zeta function $\zeta_\phi(\mathbb{C}_3,t)$ is not a rational function over $\mathbb{Q}$. 
\end{theorem}

Let $\overline{\mathbb{D}}=\{z\in\mathbb{C}_3: |z|_3\le 1\}$, and set $\overline{D}_1=\{z\in\mathbb{C}_3: |z|_3\le 3^{-1/3}\}$ and $\overline{D}_2=\{z\in\mathbb{C}_3: |z+1|_3\le 1/3\}$.  Then we have that $\phi^{-1}(\overline{\mathbb{D}})=\overline{D}_1\cup\overline{D}_1$, 
and that $\deg_{\overline{D}_1}\phi=3$ and $\deg_{\overline{D}_2}\phi=1$. 
Moreover, $\log_3|\phi'(z)|_3=1-3s$ for $z\in \overline{D}_1$ with $|z|_3=3^{-s}$, and $\log_3|\phi'(z)|_3=1$ for $z\in \overline{D}_2$
 
 For a word $w=w_0w_1\cdots w_{n-1}\in\{1,2\}^n$, let
 $$ M(w):=\#\{i:w_i=1\},\ \ \text{and}\ \ N(w):=\#\{i:w_i=2\}=n-M(w).$$
If $w$ contains both symbols $1$ and $2$, write it cyclically in the form
\begin{equation*}
 w=2^{n_1}1^{m_1}\cdots2^{n_j}1^{m_j},
 \qquad n_i,m_i\geq1.
\end{equation*}
  Define 
$$\Theta(w) :=N(w)-\frac{M(w)}2+\frac34\sum_{i=1}^j\bigl(1-3^{-m_i}\bigr).$$
Moreover, set $\Theta(2^n)=n$ and  $\Theta(1^n)=-\frac{n}{2}$. 
The definition is invariant under cyclic rotation of $w$.

A direct calculation gives the multipliers of the periodic cycles and the number of repelling cycles.
\begin{lemma}\label{lem:3n}
Every periodic point $z$ with itinerary $\omega\not= 1^n$ satisfies 
$$\log_3|(\phi^n)'(z)|_3=\Theta(\omega),$$
 and every periodic point with itinerary $1^n$ is nonrepelling.
In particular, 
$$\left|\operatorname{Fix}_{\mathrm{rep}}\bigl(\mathbb{C}_3,\phi^{\circ n}\bigr)\right|=\sum_{\substack{w\in\{1,2\}^n\\ \Theta(w)>0}} 3^{M(w)}.$$
\end{lemma}

The following estimate of $\left|\operatorname{Fix}_{\mathrm{rep}}\bigl(\mathbb{C}_3,\phi^{\circ n}\bigr)\right|$ is the key part in the proof of Theorem \ref{thm:non-rational}. 
\begin{proposition}\label{prop:number}
We have 
$$\left|\operatorname{Fix}_{\mathrm{rep}}\bigl(\mathbb{C}_3,\phi^{\circ n}\bigr)\right|=\frac{4^n}{2}+O\left(\frac{4^n}{\sqrt{n}}\right).$$
\end{proposition}

We now assume Proposition \ref{prop:number} and prove Theorem \ref{thm:non-rational}.
\begin{proof}[Proof of Theorem \ref{thm:non-rational} assuming Proposition \ref{prop:number}]
Write
$$\left|\operatorname{Fix}_{\mathrm{rep}}\bigl(\mathbb{C}_3,\phi^{\circ n}\bigr)\right|=\frac{4^n}{2}+\Delta_n.$$
Then by Proposition \ref{prop:number}, there is a constant $C>0$ such that 
$$|\Delta_n|\leq C\frac{4^n}{\sqrt n}.$$
For $|t|<1/4$, we have that
$$ \log\zeta_\phi(\mathbb{C}_3,t)=\frac12\sum_{n\geq1}\frac{(4t)^n}{n}+\sum_{n\geq1}\frac{\Delta_n}{n}t^n=-\frac12\log(1-4t)+\sum_{n\geq1}\frac{\Delta_n}{n}t^n. $$
Note that $H(t):=\sum_{n\geq1}\frac{\Delta_n}{n}t^n$ converges absolutely at $t=1/4$. Indeed, 
$$ \sum_{n\geq1}\frac{|\Delta_n|}{n}4^{-n} \leq C\sum_{n\geq1}n^{-3/2}<\infty.$$
Hence $H(t)\to H(1/4)$ as $t\nearrow1/4$.  It follows that
$$\zeta_\phi(\mathbb{C}_3,t)=(1-4t)^{-1/2}e^{H(t)}$$
has a pole of order $1/2$. Hence $\zeta_\phi(\mathbb{C}_3,t)$ is not a rational function over $\mathbb{Q}$.
\end{proof}

To establish Proposition \ref{prop:number}, we employ estimates in probability; so below, the  estimates are in the sense of almost-sure. 
 Let $\{X_i\}_{i\in\mathbb{Z}}$ be independent and  identically distributed with probabilities 
$$P(X_i=1)=\frac{3}{4}\ \ \text{and} \ \ P(X_i=2)=\frac{1}{4}.$$

For $X_i=1$, define
$A_i:=\inf\{\ell\geq1:X_{i-\ell}=2\},$ 
with $A_i=\infty$ if the set is empty. Define
$$Y_i=\begin{cases}
1,&X_i=2,\\
-\frac{1}{2}+\frac{1}{2\cdot3^{A_i-1}},&X_i=1,A_i<\infty,\\
-\frac{1}{2}, &X_i=1,A_i=\infty.
\end{cases}
$$

Set $S_n=Y_1+Y_2+\cdots+Y_n$. Then $X_n$ relates to $\Theta$ in the following sense. 
\begin{lemma}\label{lem:3/4}
For $W_n=X_1\cdots X_n$,
$$\left|\Theta(W_n)-S_n\right|\le \frac{3}{4}.$$
\end{lemma}
\begin{proof}
Let $c\geq0$ be the number of consecutive $1$'s immediately preceding $X_1$ in the two-sided sequence.
If $W_n$ contains at least one symbol $2$, write $W_n=1^a v1^b$, 
where $a,b\geq0$ and $v$ begins and ends with $2$. 
Then 
\begin{align*}
\Theta(W_n)-S_n&=\frac{1}{2}\sum_{\ell=b+1}^{b+a}3^{-(\ell-1)}-\frac{1}{2}\sum_{\ell=c+1}^{c+a}3^{-(\ell-1)}=\frac{3}{4}(1-3^{-a})3^{-b}-\frac{3}{4}(1-3^{-a})3^{-c}\\
&=\frac{3}{4}(1-3^{-a})(3^{-b}-3^{-c}).
\end{align*}
If $W_n=1^n$, then
$$\Theta(W_n)-S_n=-\frac{1}{2}\sum_{\ell=c+1}^{c+n}3^{-(\ell-1)}=-\frac{3}{4}3^{-c}(1-3^{-n}),$$
Since $|(1-3^{-a})(3^{-b}-3^{-c})|\le1$  and $|3^{-c}(1-3^{-n})|\le 1$, in either case, we have the desired inequalities. 
\end{proof}

We now compute the expected value $E(S_n)$ and the asymptotic variance
$$\sigma^2:=\lim_{n\to\infty}\frac{\mathrm{Var}(S_n)}{n}.$$
\begin{lemma}\label{lem:0}
$E(S_n)=0$ and $\sigma^2>0$. 
\end{lemma}
\begin{proof} 
Note that $E(Y_i)=0$. Indeed, since 
$$P(X_i=1,\ A_i=\ell)=\frac{1}{4}\left(\frac{3}{4}\right)^\ell,$$
we have that the expected value
\begin{align*}
E(Y_i)&=\frac{1}{4}+\sum_{\ell\geq1}\frac{1}{4}\left(\frac{3}{4}\right)^\ell\left(-\frac{1}{2}+\frac{1}{2\cdot3^{\ell-1}}\right)\\
&=\frac{1}{4}-\frac12\sum_{\ell\geq1}\frac{1}{4}\left(\frac{3}{4}\right)^\ell+\frac12\sum_{\ell\geq1}\frac{1}{4}\left(\frac{3}{4}\right)^\ell3^{1-\ell}=\frac{1}{4}-\frac{3}{8}+\frac{1}{8}=0.
\end{align*}
It follows that $E(S_n)=0$. 

To show the positivity of $\sigma^n$, we need to divide $X_1\cdots X_n$ into blocks. 
 Let $I_n$ and $J_n$ denote the numbers of consecutive symbols $1$ at the beginning
and at the end of $X_1\cdots X_n$, respectively. Then for any $m\ge 1$, we have 
$$P(I_n\geq m)\leq\left(\frac{3}{4}\right)^m\ \ \text{and}\ \ P(J_n\geq m)\leq\left(\frac{3}{4}\right)^m.$$
It follows that
$$E(I_n^2)=E\left(\sum_{m\geq1}(2m-1)\mathbf{1}_{\{I_n\geq m\}}\right)=\sum_{m\geq1}(2m-1)P(I_n\geq m)\le \sum_{m\geq1}(2m-1)\left(\frac{3}{4}\right)^m=21,$$
and similarly $E(J_n^2)\le 21$.

 We now consider blocks of the form $21^G$ where $G$ is the number of consecutive symbols $1$ following one
symbol $2$ and preceding the next. Then for any $m\ge 0$, we have  
$$P(G=m)=\frac14\left(\frac34\right)^m,$$
and hence $E(G)=3$.
Let $L_G$ denote the length of one complete block and let $\Theta_G:=\Theta(21^G)$. Then $L_G=G+1$ and 
$$\Theta_G=1+\sum_{k=1}^{G}\left(-\frac{1}{2}+\frac{1}{2\cdot 3^{k-1}}\right)=1-\frac{G}{2}+\frac{3}{4}(1-3^{-G})=\frac74-\frac{G}{2}-\frac{3}{4}\,3^{-G}.$$
It follows that $E(L_G)=4$ and $E(\Theta_G)=0$. 
Moreover,  noting that
$$\Theta_G^2=\frac{49}{16}+\frac{G^2}{4}+\frac{9}{16}3^{-2G}-\frac{7}{4}G-\frac{21}{8}3^{-G}+\frac{3}{4}G3^{-G},$$
we obtain $E[\Theta_G^2]=80/33$, and hence $\operatorname{Var}(\Theta_G)=80/33$.

Let $\tau_0$ be the first index $i\geq1$ for which $X_i=2$, and let $\tau_0<\tau_1<\tau_2<\cdots$ be the successive occurrences of the symbol $2$. For the $k$-th block 
$X_{\tau_{k-1}}\cdots X_{\tau_k-1}$,  
 we write
$$L_j:=\tau_j-\tau_{j-1},\ \ \ \text{and}\ \ \Theta_j:=\sum_{i=\tau_{j-1}}^{\tau_j-1}Y_i.$$
Then as for $(L_G, \Theta_G)$, we have $E(L_j)=4$, $E(\Theta_j)=0$ and  $\operatorname{Var}(\Theta_j)=80/33$. 

Let $j_{\max}(n)$ be the largest index such that $\tau_{j_{\max}(n)}\le n$.
Then as $n\to\infty$,
$$\frac{j_{\max}(n)}{n}\to\frac{1}{4}.$$
Indeed, noting that $L_1,\cdots, L_{j_{\max}(n)}$ are  independent and identically distributed, by the  strong law of large numbers, we conclude that 
$$\frac{L_1+\cdots+L_{j_{\max}(n)}}{j_{\max}(n)}\to 4,$$
which implies that 
$$\frac{n-(\tau_0+n-\tau_{j_{\max}(n)})}{j_{\max}(n)}\to 4.$$
It suffices to show $\tau_0/j_{\max}(n)\to0$ and $(n-\tau_{j_{\max}(n)})/j_{\max}(n)\to0$, as $n\to\infty$. 
Since $P(\tau_0>m)=(3/4)^m$,
we have $\tau_0<\infty$. Hence $\tau_0/j_{\max}(n)\to0$, since $j_{\max}(n)\to\infty$.
For $(n-\tau_{j_{\max}(n)})/j_{\max}(n)$, 
since \(\tau_{j_{\max}(n)}\leq n<\tau_{j_{\max}(n)+1}\), we have
$$0\leq n-\tau_{j_{\max}(n)}<\tau_{j_{\max}(n)+1}-\tau_{j_{\max}(n)}=L_{j_{\max}(n)+1},$$
which implies that 
$$0<\frac{n-\tau_{j_{\max}(n)}}{j_{\max}(n)}<\frac{L_{j_{\max}(n)+1}}{j_{\max}(n)}.$$
Since, for every \(\varepsilon>0\), 
$$\sum_{m\geq1}P(L_m>\varepsilon m)=\sum_{m\geq1}P(G_m>\varepsilon m-1)=\sum_{m\geq1}\left(\frac{3}{4}\right)^{\varepsilon m-1}<\infty, $$
the Borel--Cantelli lemma implies $L_m/m\to0$ as $m\to\infty$, which implies that 
$$\frac{L_{j_{\max}(n)+1}}{j_{\max}(n)}=\frac{L_{j_{\max}(n)+1}}{L_{j_{\max}(n)}+1}\frac{L_{j_{\max}(n)}+1}{L_{j_{\max}(n)}}\to0.$$
Therefore, $(n-\tau_{j_{\max}(n)})/j_{\max}(n)\to0$.

Write 
$$D_n:=S_n-\sum_{j=1}^{j_{\max}(n)}\Theta_j.$$ 
Then $|D_n|\leq I_n+J_n+1$. It follows that 
$$E(D_n^2)\leq E((I_n+J_n+1)^2)\leq 3\bigl(E(I_n^2)+E(J_n^2)+1\bigr)\le 3(21+21+1)=129.$$
and hence 
$$\operatorname{Var}(D_n)= E(D_n^2)-E(D_n)^2\leq E(D_n^2)\le 129.$$
Moreover, noting that $\Theta_1,\cdots, \Theta_{j_{\max}(n)}$ are  independent and identically distributed, we have 
$$\operatorname{Var}\left(\sum_{j=1}^{j_{\max}(n)}\Theta_j\right)=\frac{80}{33}j_{\max}(n),$$
and hence 
$$\left|\operatorname{Cov}\left(\sum_{j=1}^{j_{\max}(n)}\Theta_j,D_n\right)\right|\le\sqrt{\operatorname{Var}\left(\sum_{j=1}^{j_{\max}(n)}\Theta_j\right)\operatorname{Var}(D_n)}=O\left(\sqrt{j_{\max}(n)}\right)=O\left(\sqrt{n}\right).$$

Thus
\begin{align*}
\operatorname{Var}(S_n)&=\operatorname{Var}\left(\sum_{j=1}^{j_{\max}(n)}\Theta_j+D_n\right)=\operatorname{Var}\left(\sum_{j=1}^{j_{\max}(n)}\Theta_j\right)+\operatorname{Var}(D_n)+2\operatorname{Cov}\left(\sum_{j=1}^{j_{\max}(n)}\Theta_j,D_n\right)\\
&=j_{\max}(n)\frac{80}{33}+O\left(\sqrt{n}\right).
\end{align*}
It follows that 
$$\sigma^2=\frac{20}{33}>0.$$
Thus, the conclusion holds. 
\end{proof}
We now estimate $P(S_n>\alpha)$ for a constant $\alpha$. 
\begin{lemma}\label{lem:1/2}
 For any $\alpha\in\mathbb{R}$, 
 $$P(S_n>\alpha)=\frac{1}{2}+O\left(\frac{1}{\sqrt n}\right).$$
\end{lemma}
\begin{proof}
 By Lemma \ref{lem:0} and Berry-Esseen theorem (see \cite[Theorem1.1]{Guo19}), there is  a constant $C_0>0$
such that
$$ \sup_{u\in\mathbb R}\left|P\left(\frac{S_n}{\sigma\sqrt n}\leq u\right)-\Phi(u)\right|\leq\frac{C_0}{\sqrt n},$$
where $\Phi$ is the standard normal distribution function. Then for $\alpha>0$, substituting $u=\alpha/(\sigma\sqrt n)$, we get 
$$P(S_n>\alpha)=1-P(S_n\le\alpha)=1-\Phi\left(\frac{\alpha}{\sigma\sqrt n}\right)+O\left(\frac{1}{\sqrt n}\right)=\frac{1}{2}+O\left(\frac{1}{\sqrt n}\right),$$
since $\Phi(x)=1/2+O(x)$ as $x\to 0$. 
\end{proof}

We now prove Proposition \ref{prop:number}.
\begin{proof}[Proof of Proposition \ref{prop:number}]
For $W_n=X_1\cdots X_n$ and $w\in\{1,2\}^n$, we have
$$P(W_n=w)=\frac{3^{M(w)}}{4^n}.$$
Then by Lemma \ref{lem:3n}, we conclude that 
$$\frac{\left|\operatorname{Fix}_{\mathrm{rep}}\bigl(\mathbb{C}_3,\phi^{\circ n}\bigr)\right|}{4^n}=P(\Theta(W_n)>0).$$

It suffices to show 
$$P(\Theta(W_n)>0)=\frac{1}{2}+O\left(\frac{1}{\sqrt n}\right).$$
This follows from Lemma \ref{lem:1/2}, since by Lemma \ref{lem:3/4}, 
$$P(S_n>3/4)\le P(\Theta(W_n)>0)\le P(S_n>-3/4).$$
The proof is completed. 
\end{proof}

\begin{remark}
Theorem \ref{thm:non-rational} establishes that $\zeta_\phi(\mathbb{C}_3,t)$ is not rational, but does not determine whether it is transcendental. It would be interesting to resolve this
question. 
\end{remark}

\bibliographystyle{siam}
\bibliography{references}	

@article {Amini15,
    AUTHOR = {Amini, Omid and Baker, Matthew and Brugall\'e, Erwan and
              Rabinoff, Joseph},
     TITLE = {Lifting harmonic morphisms {I}: metrized complexes and
              {B}erkovich skeleta},
   JOURNAL = {Res. Math. Sci.},
  FJOURNAL = {Research in the Mathematical Sciences},
    VOLUME = {2},
      YEAR = {2015},
     PAGES = {Art. 7, 67},
      ISSN = {2522-0144,2197-9847},
   MRCLASS = {14G22 (11G05)},
  MRNUMBER = {3375652},
MRREVIEWER = {Lei\ Fu},
       DOI = {10.1186/s40687-014-0019-0},
       URL = {https://doi-org.libproxy1.usc.edu/10.1186/s40687-014-0019-0},
}

@article {Amini15II,
    AUTHOR = {Amini, Omid and Baker, Matthew and Brugall\'e, Erwan and
              Rabinoff, Joseph},
     TITLE = {Lifting harmonic morphisms {II}: {T}ropical curves and
              metrized complexes},
   JOURNAL = {Algebra Number Theory},
  FJOURNAL = {Algebra \& Number Theory},
    VOLUME = {9},
      YEAR = {2015},
    NUMBER = {2},
     PAGES = {267--315},
      ISSN = {1937-0652,1944-7833},
   MRCLASS = {14G22 (11G20 14T05)},
  MRNUMBER = {3320845},
MRREVIEWER = {Patrick\ Popescu-Pampu},
       DOI = {10.2140/ant.2015.9.267},
       URL = {https://doi-org.libproxy1.usc.edu/10.2140/ant.2015.9.267},
}

@book {Baker10,
    AUTHOR = {Baker, Matthew and Rumely, Robert},
     TITLE = {Potential theory and dynamics on the {B}erkovich projective
              line},
    SERIES = {Mathematical Surveys and Monographs},
    VOLUME = {159},
 PUBLISHER = {American Mathematical Society, Providence, RI},
      YEAR = {2010},
     PAGES = {xxxiv+428},
      ISBN = {978-0-8218-4924-8},
   MRCLASS = {37P50 (14G20 14G22 31C15 31C45 37P40)},
  MRNUMBER = {2599526},
MRREVIEWER = {Charles Favre},
       DOI = {10.1090/surv/159},
       URL = {https://doi.org/10.1090/surv/159},
}

@ARTICLE{Baker14,
       author = {{Baker}, Matthew and {Payne}, Sam and {Rabinoff}, Joseph},
        title = "{On the structure of nonarchimedean analytic curves}",
      journal = {arXiv e-prints},
         year = 2014,
        month = apr,
          eid = {arXiv:1404.0279},
        pages = {arXiv:1404.0279},
          doi = {10.48550/arXiv.1404.0279},
archivePrefix = {arXiv},
       eprint = {1404.0279},
 primaryClass = {math.AG},
       adsurl = {https://ui.adsabs.harvard.edu/abs/2014arXiv1404.0279B}
}

@book {Berkovich90,
    AUTHOR = {Berkovich, Vladimir},
     TITLE = {Spectral theory and analytic geometry over non-{A}rchimedean
              fields},
    SERIES = {Mathematical Surveys and Monographs},
    VOLUME = {33},
 PUBLISHER = {American Mathematical Society, Providence, RI},
      YEAR = {1990},
     PAGES = {x+169},
      ISBN = {0-8218-1534-2},
   MRCLASS = {32P05 (32C15 32C37 46S10 47S10)},
  MRNUMBER = {1070709},
MRREVIEWER = {W. Bartenwerfer},
}

@book {Benedetto19,
    AUTHOR = {Benedetto, Robert},
     TITLE = {Dynamics in one non-archimedean variable},
    SERIES = {Graduate Studies in Mathematics},
    VOLUME = {198},
 PUBLISHER = {American Mathematical Society, Providence, RI},
      YEAR = {2019},
     PAGES = {xviii+463},
      ISBN = {978-1-4704-4688-8},
   MRCLASS = {37-01 (11S82 37Pxx)},
  MRNUMBER = {3890051},
}

@article {DeMarco08,
    AUTHOR = {DeMarco, Laura and McMullen, Curtis},
     TITLE = {Trees and the dynamics of polynomials},
   JOURNAL = {Ann. Sci. \'{E}c. Norm. Sup\'{e}r. (4)},
  FJOURNAL = {Annales Scientifiques de l'\'{E}cole Normale Sup\'{e}rieure. Quatri\`eme
              S\'{e}rie},
    VOLUME = {41},
      YEAR = {2008},
    NUMBER = {3},
     PAGES = {337--382},
      ISSN = {0012-9593},
   MRCLASS = {37F10 (37F20 37F50)},
  MRNUMBER = {2482442},
MRREVIEWER = {Charles Favre},
       DOI = {10.24033/asens.2070},
       URL = {https://doi.org/10.24033/asens.2070},
}

@article{Guo19,
  author  = {Guo, Xiaoqin and Peterson, Jonathon},
  title   = {Berry--Esseen estimates for regenerative processes under
             weak moment assumptions},
  journal = {Stochastic Processes and their Applications},
  volume  = {129},
  number  = {4},
  pages   = {1379--1412},
  year    = {2019},
  doi     = {10.1016/j.spa.2018.05.001}
}

@article {Hinkkanen94,
    AUTHOR = {Hinkkanen, A.},
     TITLE = {Zeta functions of rational functions are rational},
   JOURNAL = {Ann. Acad. Sci. Fenn. Ser. A I Math.},
  FJOURNAL = {Annales Academiae Scientiarum Fennicae. Series A I.
              Mathematica},
    VOLUME = {19},
      YEAR = {1994},
    NUMBER = {1},
     PAGES = {3--10},
      ISSN = {0066-1953},
   MRCLASS = {58F20 (30D05 58F23)},
  MRNUMBER = {1246882},
MRREVIEWER = {Peter M. Makienko},
}

@ARTICLE{Hsia25,
       author = {{Hsia}, Liang-Chung and {Nie}, Hongming and {Wu}, Chenxi},
        title = "{Zeta function and entropy for non-archimedean subhyperbolic dynamics}",
      journal = {arXiv e-prints},
         year = 2025,
        month = mar,
          eid = {arXiv:2503.10018},
        pages = {arXiv:2503.10018},
          doi = {10.48550/arXiv.2503.10018},
archivePrefix = {arXiv},
       eprint = {2503.10018},
 primaryClass = {math.DS},
       adsurl = {https://ui.adsabs.harvard.edu/abs/2025arXiv250310018H}
}

@article {Kiwi15,
    AUTHOR = {Kiwi, Jan},
     TITLE = {Rescaling limits of complex rational maps},
   JOURNAL = {Duke Math. J.},
  FJOURNAL = {Duke Mathematical Journal},
    VOLUME = {164},
      YEAR = {2015},
    NUMBER = {7},
     PAGES = {1437--1470},
      ISSN = {0012-7094},
   MRCLASS = {37F45 (12J25 26E30 32G15 32H50 37P20 37P50)},
  MRNUMBER = {3347319},
MRREVIEWER = {Romain Dujardin},
       DOI = {10.1215/00127094-2916431},
       URL = {http://dx.doi.org/10.1215/00127094-2916431}
}

@ARTICLE{Kiwi22,
       author = {{Kiwi}, Jan and {Nie}, Hongming},
        title = "{The basin of infinity of tame polynomials}",
      journal = {arXiv e-prints},
         year = 2022,
        month = aug,
          eid = {arXiv:2208.14900},
        pages = {arXiv:2208.14900},
          doi = {10.48550/arXiv.2208.14900},
archivePrefix = {arXiv},
       eprint = {2208.14900},
 primaryClass = {math.DS},
       adsurl = {https://ui.adsabs.harvard.edu/abs/2022arXiv220814900K}
}

@ARTICLE{Lee15,
       author = {Lee, Junghun},
        title = "{The Artin-Mazur zeta functions of certain non-Archimedean dynamical systems}",
      journal = {arXiv e-prints},
         year = 2015,
        month = may,
          eid = {arXiv:1505.04249},
        pages = {arXiv:1505.04249},
          doi = {10.48550/arXiv.1505.04249},
archivePrefix = {arXiv},
       eprint = {1505.04249},
 primaryClass = {math.DS},
       adsurl = {https://ui.adsabs.harvard.edu/abs/2015arXiv150504249L}
}

@article {Trucco14,
    AUTHOR = {Trucco, Eugenio},
     TITLE = {Wandering {F}atou components and algebraic {J}ulia sets},
   JOURNAL = {Bull. Soc. Math. France},
  FJOURNAL = {Bulletin de la Soci\'{e}t\'{e} Math\'{e}matique de France},
    VOLUME = {142},
      YEAR = {2014},
    NUMBER = {3},
     PAGES = {411--464},
      ISSN = {0037-9484},
   MRCLASS = {37P40 (37F50 37P05 37P50)},
  MRNUMBER = {3295719},
MRREVIEWER = {Y\^{u}suke Okuyama},
       DOI = {10.24033/bsmf.2670},
       URL = {https://doi.org/10.24033/bsmf.2670},
}
\end{document}